\documentclass[11pt,a4paper]{amsart}
\usepackage[T1]{fontenc}
\usepackage[utf8]{inputenc}
\usepackage{lmodern,microtype}
\usepackage[margin=27mm]{geometry}
\usepackage{amssymb,booktabs,xcolor,tikz,enumitem}
\usepackage[authoryear,round]{natbib}
\usepackage[hidelinks]{hyperref}
\hypersetup{pdftitle={The Ramsey number R(C4,C4,K4) is 20},pdfauthor={Sven de Vries}}
\setlist[enumerate,1]{label=(\roman*)}
\newtheorem{theorem}{Theorem}[section]
\newtheorem{lemma}[theorem]{Lemma}
\newtheorem{proposition}[theorem]{Proposition}
\newtheorem{corollary}[theorem]{Corollary}
\theoremstyle{definition}
\newtheorem{computation}[theorem]{Computation}

\theoremstyle{remark}
\newtheorem{remark}[theorem]{Remark}
\newcommand{\RR}{\mathcal R}\newcommand{\BB}{\mathcal B}\newcommand{\GG}{\mathcal G}
\DeclareMathOperator{\ex}{ex}\DeclareMathOperator{\Aut}{Aut}
\newcommand{\floor}[1]{\left\lfloor #1\right\rfloor}
\title{The Ramsey number $R(C_4,C_4,K_4)$ is $20$}
\author{Sven de Vries}
\address{Department of Mathematics, Trier University, Trier, Germany}
\email{devries@uni-trier.de}
\date{28 December 2026}
\begin{document}
\begin{abstract}
We show that every colouring of the edges of $K_{20}$ in red, blue and green contains a red $C_4$, a blue $C_4$ or a green $K_4$. Together with the known colouring of $K_{19}$ this gives $R(C_4,C_4,K_4)=20$, where previously only $20\le R(C_4,C_4,K_4)\le 21$ was known. The result is computer-assisted, and we give three proofs. The first splits the problem into $94\,079$ propositional formulas, each refuted with a proof that a separate checker accepted. The second starts from one vertex of green degree eleven, takes the colouring of its green neighbourhood from a complete list and adds the remaining vertices by a direct search. The third finds two vertices of green degree eleven with at least seven common green neighbours and with balanced red and blue degrees, which leaves $154$ incidence patterns, and then glues the two green neighbourhoods along their intersection. From the first proof to the third the structural insight grows and the computing time falls. We also report a comparison of the catalogues used by the proofs, and a computed list of the $48$ colourings of $K_{19}$ that have a vertex of green degree eleven. The theorem $R(C_4,C_4,K_4)=20$ is also formalized in Lean, along the lines of the second and of the third proof but with separate computations. The formal proofs rely on compiled evaluation and not on the Lean kernel alone. Further results are $27\le R(C_4,C_4,K_5)\le32$ and, using a bound from a recent preprint, $R(C_4,C_4,K_3,K_4)\le72$ and $R(C_4,C_4,K_4,K_4)\le170$.
\end{abstract}
\maketitle

\section*{Preamble}
\noindent This paper was produced with substantial use of two generative AI systems, Claude (Anthropic) and ChatGPT (OpenAI). The author chose the problem, following a suggestion by Claude, directed the work, has checked all proofs and takes full responsibility for the content of this paper. The paper has not yet been refereed. Details on the use of AI are given in the section ``AI usage'' at the end of the paper, in front of the references.

\section{Introduction and used literature}
For graphs $G_1,G_2,G_3$ the Ramsey number $R(G_1,G_2,G_3)$ is the least $n$ such that every colouring of the edges of $K_n$ with three colours contains a copy of $G_i$ in colour $i$ for some $i$. We use the colours red, blue and green. A colouring is \emph{admissible} if its red and blue graphs contain no $C_4$ and its green graph contains no $K_4$. Cycles are ordinary, not necessarily induced, subgraphs. Thus $R(C_4,C_4,K_4)$ is the least $n$ for which $K_n$ has no admissible colouring.

\citet*{xsr} proved $19\le R(C_4,C_4,K_4)\le 22$. \citet[Theorem~6]{dd} gave an admissible colouring of $K_{19}$, which raised the lower bound to $20$. \citet*{bdd} listed the number among the open cases for graphs on at most four vertices. \citet{lp} lowered the upper bound to $21$ by semidefinite programming, and the current revision of Radziszowski's survey~\citeyearpar[\S6.3.3(a)]{ds1} records the interval $20$--$21$. \citet[Chapter~5]{narvaez} set out to prove the value $20$ by exhaustive extension, but completed only a fraction of the computation. The bound $21$ enters recent upper bounds for four-colour Ramsey numbers~\citep{br}. The neighbouring value $R(C_4,C_4,K_3)=12$ is due to \citet{schulte}, see also \citet*{akm} and \citet[Table~XII]{ds1}. We found no published determination of $R(C_4,C_4,K_4)$. Section~\ref{sec:consequences} gives consequences of the new value for some larger Ramsey numbers.

\begin{theorem}[computer-assisted]\label{thm:main}
No colouring of $K_{20}$ is admissible, and therefore \[R(C_4,C_4,K_4)=20.\]
\end{theorem}

The paper contains three proofs of Theorem~\ref{thm:main}, which share a starting point. A green neighbourhood spans no green triangle, so by $R(C_4,C_4,K_3)=12$~\citep{schulte,akm} every green degree is at most eleven, and the red and the blue graph have at most $\ex(20,C_4)=46$ edges each~\citep{cfs}. From these two facts \citet*{xsr} obtained the bound $22$ by counting edges. For $K_{20}$ the count gives no contradiction, but it leaves at least $98$ green edges. A vertex of green degree eleven is called a \emph{root}. The colouring on the green neighbourhood of a root has no green triangle and is called a \emph{core}.

The SAT proof, in Section~\ref{sec:sat}, was found first and needs the least preparation. It works with one vertex. If there is a root, the core on its green neighbourhood and the numbers of its red and blue neighbours are prescribed, and a SAT solver decides whether the rest can be coloured. If there is no root, then by the edge count the red or the blue graph has at least $45$ edges. It is then one of $17$ graphs, and this graph is prescribed instead. This gives $94\,079$ formulas, all of which are unsatisfiable. To prescribe the neighbourhoods of one vertex from complete lists and to leave the rest to a SAT solver is the way in which Codish, Frank, Itzhakov and Miller proved $R(4,3,3)=30$~\citeyearpar{cfim}, and the symmetry breaking used here is a variant of the row ordering of~\citet{cmps}. A dense $C_4$-free graph was prescribed as one colour in~\citet{xsr}, for the lower bound $19$. Unlike in~\citet{cfim}, every formula was refuted with a proof in the LRAT format~\citep{lrat} that a separate checker accepted. Of the three proofs it has the shortest reduction and the largest computation.

The one-root proof, in Section~\ref{sec:oneroot}, was found last. It also starts from one root $u$ and the core on its green neighbourhood $X$, but it uses a direct search in place of a SAT solver. The eight vertices outside $X\cup\{u\}$ are added one at a time, as in the one-vertex extensions of~\citet{mr}, of~\citet{llr} and of~\citet{narvaez}. Two devices keep the search small. Of the eight vertices, the one whose edges to $X$ come first in a fixed order is placed first, which uses the symmetry among them. And the bound eleven on the green degrees gives a lower bound on the number of nongreen edges that each placed vertex still needs, so that at every step the search can branch on a small set of possibilities of which one must occur. Both are elementary consequences of the degree bound and of the absence of red and blue four-cycles. The search takes about a tenth of the processor time of the SAT proof.

The two-root proof, in Section~\ref{sec:tworoot}, uses the most structure and has the smallest search. It shows that there are at least four roots, and that two of them are joined by a nongreen edge, have at least seven common green neighbours and have balanced red and blue degrees. This leaves $154$ patterns for the edges at the two roots. For each pattern a search starts from the core at one root, taken from a complete list, and builds the neighbourhood of the other root and the rest of the colouring. To take the neighbourhood of a vertex from a complete list and to search for the rest is the gluing method by which McKay and Radziszowski proved $R(4,5)=25$~\citeyearpar{mr}. \citet{angmck} glued the neighbourhoods of two vertices along their intersection to prove $R(5,5)\le48$. For the present number \citet[Chapter~5]{narvaez} set up a search from two roots that are not joined in green, of which only a fraction was completed.

The proofs are presented in this order, which is not the order in which they were found. The SAT proof assumes least and leaves most to the computer; the one-root proof replaces the solver by a search of its own; the two-root proof adds structural results and needs the least computing time. The recorded processor times are $120.5$ hours for the certified formulas, $11.3$ hours for the one-root search and about six hours for all computations of the two-root proof in its second implementation (Table~\ref{tab:effort}). The two-root proof pays for this with more separate computations: four beyond those of Section~\ref{sec:prelim}, where each of the other two proofs has one.

\begin{figure}[tp]
\centering
\begin{tikzpicture}[x=0.985cm,>=stealth,every node/.style={font=\footnotesize},
 st/.style={draw,align=center,inner sep=3pt,minimum height=8.5mm},
 cp/.style={draw,rounded corners=4pt,fill=black!10,align=center,inner sep=3pt,minimum height=8.5mm},
 th/.style={draw,very thick,align=center,inner sep=4pt},
 hd/.style={font=\small\bfseries}]
\node[hd] at (3.93,1.0) {SAT proof (Section~\ref{sec:sat})};
\node[cp] (fC) at (2.15,0) {Comp.~\ref{comp:cores}: cores,\\$\Delta(\GG)\le11$};
\node[cp] (fD) at (5.7,0) {Comp.~\ref{comp:dense}: graphs with\\$45$ or $46$ edges};
\node[st] (fA) at (2.15,-1.45) {Case A, a root:\\$94\,060$ formulas};
\node[st] (fB) at (5.7,-1.45) {Case B, no root:\\$19$ formulas};
\node[cp] (fS) at (3.93,-2.9) {Comp.~\ref{comp:sat}: all formulas\\refuted, proofs checked};
\node[th] (fM) at (3.93,-4.2) {Theorem~\ref{thm:main}};
\draw[->] (fC)--(fA);\draw[->] (fC)--(fB);\draw[->] (fD)--(fB);
\draw[->] (fA)--(fS);\draw[->] (fB)--(fS);\draw[->] (fS)--(fM);
\node[hd] at (3.93,-5.25) {One-root proof (Section~\ref{sec:oneroot})};
\node[cp] (tC) at (2.15,-6.25) {Comp.~\ref{comp:cores}: cores,\\$\Delta(\GG)\le11$};
\node[cp] (tD) at (5.7,-6.25) {Comp.~\ref{comp:dense}: dense\\graphs, packing};
\node[st] (tL) at (2.15,-7.7) {Lemmas~\ref{lem:demand}, \ref{lem:need}:\\demand and need};
\node[st] (tR) at (5.7,-7.7) {Cor.~\ref{cor:oneroot}:\\a root exists};
\node[cp] (tS) at (3.93,-9.15) {Comp.~\ref{comp:one}: search from\\one root and its core};
\node[th] (tM) at (3.93,-10.45) {Theorem~\ref{thm:main}};
\draw[->] (tC)--(tL);\draw[->] (tC)--(tR);\draw[->] (tD)--(tR);
\draw[->] (tL)--(tS);\draw[->] ([xshift=5mm]tR.south)|-(tM.east);\draw[->] (tS)--(tM);
\draw[->] (tC.west)--++(-0.45,0)|-(tS.west);
\node[hd] at (11.85,1.0) {Two-root proof (Sections~\ref{sec:prelim}, \ref{sec:tworoot})};
\node[cp] (mC) at (10.05,0) {Comp.~\ref{comp:cores}: cores,\\$\Delta(\GG)\le11$};
\node[cp] (mD) at (13.65,0) {Comp.~\ref{comp:dense}: dense\\graphs, packing};
\node[st] (mR) at (10.05,-1.45) {Cor.~\ref{cor:oneroot}:\\a root exists};
\node[cp] (mF) at (13.65,-1.45) {Comp.~\ref{comp:fixed}: red\\graph fixed};
\node[st] (mT) at (10.05,-2.9) {Prop.~\ref{prop:four}: $e(\RR),e(\BB)\le44$,\\at least four roots};
\node[cp] (mO) at (13.65,-2.9) {Comp.~\ref{comp:overlap}:\\$2\,173$ formulas};
\node[st] (mH) at (10.05,-4.35) {Prop.~\ref{prop:overlap}: two roots\\with overlap $\ge7$};
\node[cp] (mL) at (13.65,-4.35) {Comp.~\ref{comp:low}:\\$52$ graphs};
\node[st] (mP) at (10.05,-5.8) {Prop.~\ref{prop:pair}: such a pair,\\balanced; $154$ patterns};
\node[st] (mB) at (13.65,-5.8) {Lemma~\ref{lem:balance}:\\$2\mu_F>k_F$};
\node[cp] (mG) at (11.85,-7.25) {Comp.~\ref{comp:glue}: gluing search from\\the cores (Lemmas~\ref{lem:cross}, \ref{lem:pq})};
\node[th] (mM) at (11.85,-8.7) {Theorem~\ref{thm:main}};
\draw[->] (mC)--(mR);\draw[->] (mD)--(mR);\draw[->] (mD)--(mF);
\draw[->] (mR)--(mT);\draw[->] (mF)--(mT);
\draw[->] (mT)--(mH);\draw[->] (mO)--(mH);
\draw[->] (mH)--(mP);\draw[->] (mL)--(mB);\draw[->] (mB)--(mP);
\draw[->] (mP)--(mG);\draw[->] (mG)--(mM);
\draw[->] (mC.west)--++(-1.0,0)|-(mG.west);
\draw[->] (mC.west)--++(-1.0,0)|-(mT.west);
\draw[->] ([xshift=3.5mm]mT.south west)--([xshift=3.5mm]mT.south west|-mP.north);
\end{tikzpicture}
\caption{The three proofs of Theorem~\ref{thm:main}. The diagrams show the upper bound; the lower bound is the matrix for $K_{19}$ in Appendix~\ref{app:lower}. An arrow means that a statement is used for the next one. Computations are shaded. The bound $\Delta(\GG)\le11$ is drawn where a proof uses it directly; it also enters Computations~\ref{comp:fixed} and~\ref{comp:low} and Proposition~\ref{prop:overlap}. In the SAT proof the lists of cores and of dense graphs were computed by separate programs and agree with those of Computations~\ref{comp:cores} and~\ref{comp:dense}; Case~B uses the list of graphs but not the packing search. In the one-root proof the search of Computation~\ref{comp:one} runs over all cores, and the root is needed only in the last step. The values of $\ex(n,C_4)$ and the extremal graphs from the literature, Lemmas~\ref{lem:r6} and~\ref{lem:join} and the symmetry breaking of Lemma~\ref{lem:lex} are used without being drawn.}\label{fig:proofs}
\end{figure}
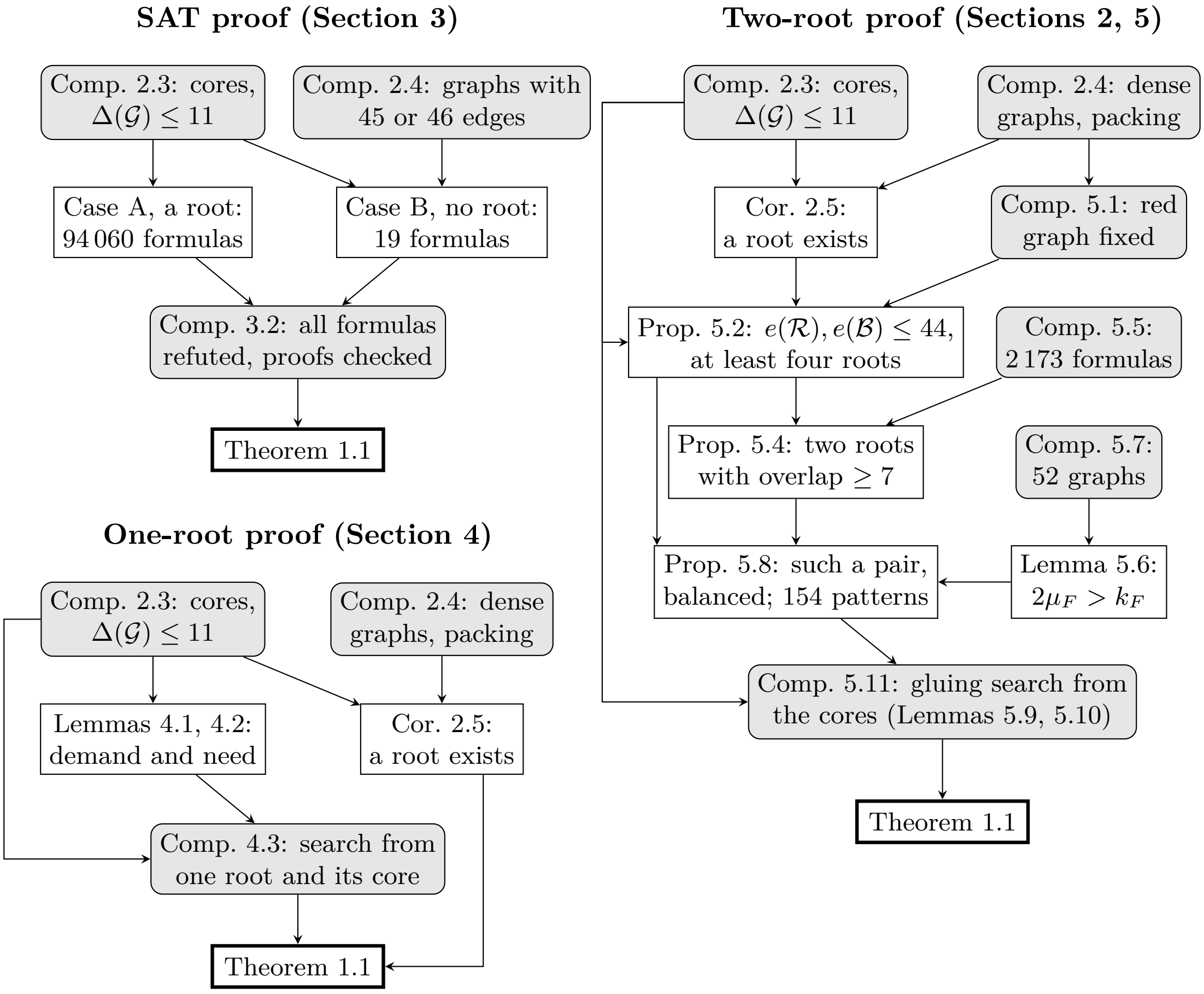

Figure~\ref{fig:proofs} shows which statements and computations each of the three proofs uses. The results that more than one proof uses are collected in Section~\ref{sec:prelim}, with a note on the proof in which each was first found. Sections~\ref{sec:sat}, \ref{sec:oneroot} and~\ref{sec:tworoot} then contain what is particular to each proof.

Theorem~\ref{thm:main} has also been formalized in Lean, along the two-root route and along the one-root route. Section~\ref{sec:lean} describes both formal proofs. They use computations of their own, and we count them as a formalization and not as a fourth proof. Section~\ref{sec:evidence} states what has been checked and how. The SAT proof gives the following by-product, which is not part of the formalization.

\begin{theorem}[computer-assisted]\label{thm:k19}
Up to isomorphism and exchange of red and blue there are exactly $48$ admissible colourings of $K_{19}$ with a vertex of green degree eleven. None of them extends to an admissible colouring of $K_{20}$.
\end{theorem}

\citet{wesley} recently used SAT solvers for lower bounds on multicolour Ramsey numbers. Statements labelled \emph{Computation} are the finite results on which the deductions rest.

\section{Preliminaries}\label{sec:prelim}
This section collects the results on which more than one of the three proofs rests: two local rules (Lemmas~\ref{lem:r6} and~\ref{lem:join}), the list of cores of order eleven (Computation~\ref{comp:cores}), the lists of dense graphs without a four-cycle (Computation~\ref{comp:dense}) and the existence of a root (Corollary~\ref{cor:oneroot}). Footnotes to the results say in which of the proofs each was first found.

\subsection{Local restrictions}\label{sec:local}
We write $\RR,\BB,\GG$ for the red, blue and green graphs of a colouring, $e(F)$ for the number of edges of a graph $F$, $N_F(x)$ and $d_F(x)$ for the neighbourhood and degree of $x$ in $F$, and $c_F(x,y)=|N_F(x)\cap N_F(y)|$ for $x\ne y$. All three proofs use the equivalence
\begin{equation}\label{eq:c4}
F\text{ contains no }C_4\iff c_F(x,y)\le 1\text{ for all }x\ne y
\end{equation}
throughout. Two common neighbours of $x$ and $y$ complete a four-cycle, and opposite vertices of a four-cycle have two common neighbours.

\begin{lemma}\label{lem:r6}
$R(C_4,C_4)=6$. Consequently, in an admissible colouring the green graph has independence number at most $5$, and $c_\GG(x,y)\le5$ for every green edge $xy$.
\end{lemma}
\begin{proof}
The value $R(C_4,C_4)=6$ was determined by~\citet{chh}.

An independent set of $\GG$ is coloured red and blue only, so it has at most five vertices. The common green neighbours of a green edge form an independent set of $\GG$, since a green edge among them would complete a green $K_4$.
\end{proof}

We often add vertices to a coloured set $D$. The \emph{star} of a new vertex $x$ is the ordered partition $(R_x,B_x,G_x)$ of $D$ given by the colours of the edges from $x$. It is \emph{legal} if adding $x$ alone keeps the colouring admissible. By~\eqref{eq:c4} this means that no two vertices of $R_x$ have a common red neighbour in $D$, no two vertices of $B_x$ have a common blue neighbour in $D$, and $G_x$ spans no green triangle.

\begin{lemma}[Joining rule]\label{lem:join}
Let $x,y$ have legal stars on the same admissibly coloured set $D$. If $|R_x\cap R_y|>1$ or $|B_x\cap B_y|>1$, then no colour is possible for $xy$. Otherwise red is possible exactly if no red edge joins $R_x$ to $R_y$, blue is possible exactly if no blue edge joins $B_x$ to $B_y$, and green is possible exactly if $G_x\cap G_y$ spans no green edge.\footnote{The rule was first stated in the two-root proof, where every search rests on it. The one-root proof uses it in the same way. The SAT proof has no counterpart, since there these conditions are clauses of the formulas.}
\end{lemma}
\begin{proof}
Only forbidden subgraphs that use both $x$ and $y$ matter. A four-cycle has $x,y$ either as opposite vertices, which is the intersection condition, or as consecutive vertices, in which case it uses $xy$ and an edge of the same colour in $D$. The other two vertices of a green $K_4$ through $x$ and $y$ form a green edge in $G_x\cap G_y$.
\end{proof}

\subsection{Cores of order eleven}\label{sec:cores}
The green neighbourhood of a vertex spans no green triangle. We call a colouring of $K_m$ a \emph{core} if it has no red $C_4$, no blue $C_4$ and no green triangle. The known value $R(C_4,C_4,K_3)=12$~\citep{schulte,akm} says that the largest cores have order eleven. We recompute this bound.

\begin{computation}\label{comp:cores}
Up to vertex permutation and exchange of red and blue there are $9\,408$ cores of order eleven. Their green graphs have $575$ isomorphism types. No core of order eleven extends to a core of order twelve.\footnote{A complete list of the cores of order eleven was first computed for the SAT proof, in the form of the $18\,812$ cores up to vertex permutation alone that Section~\ref{sec:sat} uses. That proof took the bound~\eqref{eq:delta} from the value $R(C_4,C_4,K_3)=12$~\citep{schulte,akm}. The count of $9\,408$ cores up to exchange of red and blue, the $575$ green types, Table~\ref{tab:cores} and the computation that no core extends to order twelve were first found in the two-root proof. The two lists were made by different programs and agree, see Section~\ref{sec:evidence}.}
\end{computation}

\emph{Generation.} Since $\ex(11,C_4)=18$~\citep{cfs}, the green graph $H$ of a core of order eleven has at least $55-2\cdot18=19$ edges, and at most $30$ by Mantel's theorem. The program \texttt{geng} from the package nauty~\citep{nauty} lists $12\,660$ triangle-free graphs in this range. For each of them we enumerate the red--blue colourings of the \emph{complement} $\overline H$ in which no four-cycle of $\overline H$ is monochromatic, and call them \emph{$C_4$-free two-colourings}. We fix the colour of a first edge, propagate the forced fourth edge of every cycle with three edges of one colour, and branch otherwise. Isomorphic colourings are identified by a canonical form of a two-layer graph that carries the red graph on one layer and the blue graph on the other. Table~\ref{tab:cores} gives the counts. Its third column takes one labelled graph $H$ of each green type and counts the $C_4$-free two-colourings of $\overline H$ before isomorphic ones are identified, where a colouring and the one with red and blue exchanged count once.

\begin{table}[ht]
\centering
\begin{tabular}{rrrr}
\toprule
$e(H)$ & green types & $C_4$-free two-colourings of $\overline H$ & cores\\ \midrule
19&21&34&23\\ 20&146&823&388\\ 21&196&5\,293&1\,764\\ 22&131&16\,198&3\,060\\
23&54&22\,628&2\,663\\ 24&19&23\,272&1\,202\\ 25&6&21\,348&273\\ 26&2&4\,896&35\\ \midrule
Total&575&94\,492&9\,408\\ \bottomrule
\end{tabular}
\medskip
\caption{Cores of order eleven by number of green edges. The two-colourings are counted for a fixed labelling of $H$. Both they and the cores are counted up to exchange of red and blue, and the cores also up to relabelling. There are none with $27$ to $30$ green edges.}\label{tab:cores}
\end{table}

For the extension to order twelve one applies the test for a single legal star, with $G_x$ required to be independent in green. No core admits such a star. Every larger core would contain one of order twelve, so
\begin{equation}\label{eq:delta}
\Delta(\GG)\le11\quad\text{in every admissible colouring.}
\end{equation}
Appendix~\ref{app:pentagon} gives a proof without computation that the green graph of every core of order eleven contains an induced pentagon. It follows that $e(H)\le5+12+9=26$, in agreement with Table~\ref{tab:cores}: the pentagon has five edges, each of the other six vertices has at most two neighbours on it because $H$ is triangle-free, and these six vertices span at most nine edges by Mantel's theorem.

\subsection{Dense graphs and the existence of a root}\label{sec:dense}
Recall that a root is a vertex of green degree eleven.
We use the values of \citet*[Theorem~2]{cfs}:
\begin{center}
\begin{tabular}{lrrrrrrrrrr}
\toprule
$n$&11&12&13&14&15&16&17&18&19&20\\ \midrule
$\ex(n,C_4)$&18&21&24&27&30&33&36&39&42&46\\ \bottomrule
\end{tabular}
\end{center}
The extremal graphs of orders $18$ and $20$ are unique, and there are five of order $19$.

All $C_4$-free graphs on $n$ vertices with at least $m_n$ edges can be generated recursively. Deleting a vertex of minimum degree from a graph with $m$ edges leaves at least $m-\floor{2m/n}$ edges, and this expression does not decrease with $m$. So it suffices to know the graphs of order $n-1$ with at least
\begin{equation}\label{eq:thr}
m_{n-1}=m_n-\floor{2m_n/n}
\end{equation}
edges. Let a parent have $m$ edges and minimum degree $\delta$, and let the new vertex have degree $d$ and minimum degree in the child. Then $\max(0,m_n-m)\le d\le\min(\delta+1,\floor{2m/(n-2)})$, where the last bound comes from $nd\le2(m+d)$. If $d=\delta+1$, then all vertices of degree $\delta$ must be neighbours of the new vertex. By~\eqref{eq:c4} the new neighbourhood may be any $d$-set that satisfies these conditions and contains no two vertices with a common neighbour.

\begin{computation}\label{comp:dense}
There are $1\,195$, $16$ and $1$ graphs without a four-cycle on $20$ vertices with $44$, $45$ and $46$ edges, and none with more.\footnote{The lists of graphs were first computed for the SAT proof. It uses the $17$ graphs with $45$ or $46$ edges, and its notes also record the total of $1\,212$ graphs with at least $44$ edges. The second statement, on the placement of two graphs, was first found in the two-root proof.} No two of them with at least $90$ edges in total can be placed edge-disjointly on the same $20$ vertices so that their union has minimum degree at least nine and the complement of the union contains no $K_4$.
\end{computation}

The second statement concerns $1\,195+\binom{17}{2}+16+1=1\,348$ unordered pairs, namely those with $44+46$, $45+45$, $45+46$ and $46+46$ edges. For a pair $F,J$ we search for a bijection $f\colon V(F)\to V(J)$. A match $i\mapsto j$ needs $d_F(i)+d_J(j)\ge9$, and the excess over nine sums to $2(e(F)+e(J)-90)$. An edge of $F$ must be mapped to a non-edge of $J$. Whenever three matched vertices form a triangle covered by neither graph, every later vertex must be adjacent to one of them in $F$ or, through its image, in $J$. These conditions are necessary, and the last one detects every uncovered $K_4$ when its fourth vertex is matched. All branches fail.

\begin{corollary}\label{cor:oneroot}
Every admissible colouring of $K_{20}$ has a root.\footnote{That an admissible colouring of $K_{20}$ has a root was first shown in the SAT proof. It is Case~B of Section~\ref{sec:sat}, which refutes the alternative with $19$ formulas. The proof given here, from the placement search of Computation~\ref{comp:dense}, is that of the two-root proof.}
\end{corollary}
\begin{proof}
By~\eqref{eq:delta} the alternative is that all green degrees are at most ten. Then $\RR\cup\BB$ has minimum degree at least nine and at least $90$ edges. Each of the two graphs has at most $46$ edges, hence at least $44$. This is a placement excluded by Computation~\ref{comp:dense}.
\end{proof}

\section{The SAT proof: a case split with certificates}\label{sec:sat}
This proof was found first. Of the three proofs it needs the least preparation: the edge count, the two catalogues of Section~\ref{sec:prelim} and a SAT solver. Every one of its formulas was refuted with a certificate that a separate checker accepted. A direct SAT encoding of $K_{20}$, with symmetry breaking or with only the degrees of one vertex fixed, was undecided after 30 minutes per run. The same runs could not even reprove the known bound $21$. What made the problem tractable was to fix the entire colouring inside one green neighbourhood, which determines $74$ of the $190$ edges. If there is no vertex of green degree eleven, fixing the entire red graph takes its place.

The proof combines three known techniques. The first is to prescribe the colouring on the neighbourhood of one vertex from a complete list and to let a SAT solver decide whether it can be completed. \citet*{cfim} proved $R(4,3,3)=30$ in this way. They call the step an embedding and note that the completion of a partial colouring is known as gluing in the literature on Ramsey numbers, compare~\citet{mr}. The second technique is symmetry breaking by a lexicographic order on the rows of the colour matrix, studied by \citet*{cmps}. The third is proof logging. The solver CaDiCaL~\citep{cadical} writes a proof for each unsatisfiable formula in the LRAT format of \citet*{lrat}, and a separate program checks it. A proof built from these techniques has two parts. A short argument shows that every admissible colouring of $K_{20}$ falls under at least one of finitely many cases. Each case prescribes part of the colouring, a propositional formula says that the rest can be completed, and the theorem follows when every formula is unsatisfiable. With the proofs written by the solver, the second part can be checked without trust in the solver.

In outline: by the edge count, an admissible colouring of $K_{20}$ has a vertex of green degree eleven, or all its green degrees are at most ten. In Case~A the colouring on the green neighbourhood of that vertex is one of $18\,812$ cores, and its eight nongreen edges split into red and blue in one of five ways. Each of the $94\,060$ combinations gives a formula in which the $19$ edges at the vertex and the $55$ edges of the core are prescribed. In Case~B the red graph, after an exchange of colours, has at least $45$ edges. It is one of $17$ graphs and is prescribed as a whole, which gives $19$ formulas. Computation~\ref{comp:sat} states that all $94\,079$ formulas are unsatisfiable. Case~A differs from~\citet{cfim} in two respects. There the neighbourhoods of the vertex in all three colours are prescribed from lists. Here only the green one is, and the red and the blue neighbourhood are restricted by their sizes and by the ordering of Lemma~\ref{lem:lex}. And \citet{cfim} report that proofs of unsatisfiability would be of unmanageable size in their application, whose last case alone has $78\,892$ instances. The formulas here are easy enough for every one of them to be refuted with a checked proof. Case~B has a precedent in~\citet{xsr}, where the extremal $C_4$-free graph on $18$ vertices is prescribed as one colour and a computer colours its complement, which gives the lower bound $19$. Here the same step is applied to all $C_4$-free graphs on $20$ vertices with at least $45$ edges, and it ends in refutations. A prescribed red graph is also the basis of the search in Section~\ref{sec:fixed} of the two-root proof. The reduction to the two cases is the edge count of~\citet{xsr} with $\ex(20,C_4)=46$ from~\citet{cfs}.

\subsection{The two cases}
Let an admissible colouring of $K_{20}$ be given. By $\ex(20,C_4)=46$ we have $e(\GG)\ge190-92=98$. So the average green degree exceeds nine, and by~\eqref{eq:delta} the maximum green degree is $10$ or $11$.

\emph{Case A: some vertex $v_0$ has green degree eleven.} Exchange red and blue if necessary so that $v_0$ has at least as many red as blue neighbours. The numbers of red and blue neighbours are then the \emph{splits} $(8,0)$, $(7,1)$, $(6,2)$, $(5,3)$ or $(4,4)$. The colouring on $N_\GG(v_0)$ is a core of order eleven. The colour symmetry has been used, so we need all cores up to vertex permutation alone, of which there are $18\,812$. For each core and each of the five splits, a formula states that a completion exists.\footnote{\label{fn:sat}In detail: let $V$ be the set of the $20$ vertices, and let $x^c_{ab}$ say that the pair $ab$ has colour $c\in\{\RR,\BB,\GG\}$. Let $A$ and $B$ be the sets of the red and blue neighbours of $v_0$ prescribed by the split, let $X$ be the set of its green neighbours, and let $\kappa(ab)$ be the colour of the pair $ab$ in the core. The formula consists of the following conditions.
\begin{alignat*}{3}
&x^\RR_{ab}\vee x^\BB_{ab}\vee x^\GG_{ab}
 &\ \ &\forall\,\{a,b\}\subseteq V&\ \ &\text{(some colour)}\\
&\neg x^c_{ab}\vee\neg x^{c'}_{ab}
 &&\forall\,\{a,b\}\subseteq V,\ \forall\,c\ne c'&&\text{(one colour)}\\
&\neg x^\GG_{ab}\vee\neg x^\GG_{ac}\vee\neg x^\GG_{ad}\vee\neg x^\GG_{bc}
 \vee\neg x^\GG_{bd}\vee\neg x^\GG_{cd}
 &&\forall\,\{a,b,c,d\}\subseteq V&&\text{(no green $K_4$)}\\
&\neg x^F_{ab}\vee\neg x^F_{bc}\vee\neg x^F_{cd}\vee\neg x^F_{da}
 &&\forall\text{ four-cycles }abcd,\ \forall\,F\in\{\RR,\BB\}&&\text{(no $C_4$)}\\
&x^\GG_{v_0a}\ (a\in X),\quad x^\RR_{v_0a}\ (a\in A),\quad x^\BB_{v_0a}\ (a\in B)
 &&&&\text{(edges at $v_0$)}\\
&x^{\kappa(ab)}_{ab}
 &&\forall\,\{a,b\}\subseteq X&&\text{(fixed core)}\\
&\textstyle\sum_{y\ne v}x^\GG_{vy}\le11
 &&\forall\,v\ne v_0&&\text{(degree bound)}\\
&(c_{ay})_{y\ne v_0,a,b}\le_{\mathrm{lex}}(c_{by})_{y\ne v_0,a,b}
 &&\forall\,a<b\text{ in }A,\ \forall\,a<b\text{ in }B&&\text{(row order)}
\end{alignat*}
Here $c_{ay}$ is the colour of $ay$, with red $<$ blue $<$ green. Every set of four vertices carries three four-cycles. The last two lines are written as clauses with auxiliary variables.} It has a variable for every edge and colour, exactly one of which is true per edge. For every four vertices one clause forbids a green $K_4$ and six clauses forbid the red and blue four-cycles. In addition it contains the $19+55$ fixed edges, the bound of eleven on all green degrees, and the ordering of Lemma~\ref{lem:lex} within the red and within the blue neighbourhood of $v_0$. These are $5\cdot18\,812=94\,060$ formulas.

\emph{Case B: all green degrees are at most ten.}\footnote{This case is impossible by the computation that yields Corollary~\ref{cor:oneroot}. But that computation was not available when the SAT proof was found, and Case~B takes much less time than Case~A.} Then $e(\GG)\le100$ and $e(\RR)+e(\BB)\ge90$. Exchange colours so that $e(\RR)\ge e(\BB)$. Then $\RR$ is one of the $17$ graphs with $45$ or $46$ edges from Computation~\ref{comp:dense}. Put
\[
\Delta=2\bigl(e(\RR)+e(\BB)\bigr)-180=\sum_v\bigl(10-d_\GG(v)\bigr).
\]
All summands are non-negative, so $10-\Delta\le d_\GG(v)\le10$ for every $v$. If $e(\RR)=45$, then $e(\BB)=45$ and $\Delta=0$, which gives $16$ formulas. If $e(\RR)=46$, then $e(\BB)\in\{44,45,46\}$ and $\Delta\in\{0,2,4\}$, which gives three. Each formula fixes $\RR$, the number of blue edges and these degree bounds, and uses no symmetry breaking.\footnote{In detail: for every pair $ab$ that is not an edge of the fixed graph $\RR$ a variable $y_{ab}$ says that $ab$ is blue; otherwise it is green. Let $m$ be the prescribed number of blue edges.
\begin{alignat*}{3}
&\neg y_{ab}\vee\neg y_{bc}\vee\neg y_{cd}\vee\neg y_{da}
 &\ \ &\forall\text{ four-cycles }abcd\text{ without edge of }\RR&\ \ &\text{(no blue $C_4$)}\\
&y_{ab}\vee y_{ac}\vee y_{ad}\vee y_{bc}\vee y_{bd}\vee y_{cd}
 &&\forall\,\{a,b,c,d\}\text{ without edge of }\RR&&\text{(no green $K_4$)}\\
&\textstyle\sum_{ab}y_{ab}=m
 &&&&\text{(blue edges)}\\
&\textstyle9-d_\RR(v)\le\sum_{w}y_{vw}\le9-d_\RR(v)+\Delta
 &&\ \ \forall\,v&&\text{(green degrees)}
\end{alignat*}
The last line says $10-\Delta\le d_\GG(v)\le10$. The last two lines are written as clauses with auxiliary variables.} Corollary~\ref{cor:oneroot} also excludes this case. Its proof in Section~\ref{sec:dense} uses both statements of Computation~\ref{comp:dense}, the lists of dense graphs and the packing search. The $19$ formulas here use the list of the $17$ graphs with $45$ or $46$ edges, but not the packing search. We keep them because their refutations are certified.

\subsection{Symmetry breaking}
Order the colours as red $<$ blue $<$ green. For a symmetric matrix $M$ over the colours, with the diagonal ignored, let $\sigma(M)$ be the word that lists the entries above the diagonal row by row.

\begin{lemma}\label{lem:lex}
Let $\Gamma$ be a group of vertex permutations, and let $M$ have the lexicographically least word $\sigma(M)$ in its orbit under $\Gamma$. If the transposition $(i\,j)$ with $i<j$ lies in $\Gamma$, then row $i$ of $M$ is lexicographically at most row $j$ on the columns other than $i$ and $j$.
\end{lemma}
\begin{proof}
Let $M'$ be the image of $M$ under the transposition. Then $\sigma(M)\le\sigma(M')$. In a row $k<i$ the transposition exchanges the entries in columns $i$ and $j$. In row $i$ it replaces the entry in column $k$, for $k>i$ and $k\ne j$, by $M_{jk}$, and it leaves $M_{ij}$ unchanged. Let $k$ be the first column other than $i,j$ in which rows $i$ and $j$ differ. If $k<i$, then the first difference between $\sigma(M)$ and $\sigma(M')$ is at position $(k,i)$. If $k>i$, it is at position $(i,k)$. In both cases minimality gives $M_{ik}<M_{jk}$. If there is no such $k$, the rows agree.
\end{proof}

In Case~A we take for $\Gamma$ the permutations that preserve the red and the blue neighbourhood of $v_0$ and fix all other vertices. They change neither the fixed core nor the split. This is a block version of the row ordering studied in~\citet{cmps}.

\subsection{Results}
\begin{computation}\label{comp:sat}
All $94\,079$ formulas are unsatisfiable.
\end{computation}
CaDiCaL~3.1.0~\citep{cadical} wrote a proof in the LRAT format~\citep{lrat} for each formula, and the program \texttt{lrat-check} accepted all of them. Case~A took $407\,861$ CPU seconds, with at most $264$ seconds per formula. Case~B took $26\,047$ seconds. The wall time was $10.2$ hours on twelve cores. The proofs were passed directly to the checker and not stored. For every formula the SHA-256 digest was recorded, so that each of them can be regenerated and checked again. Two errors in the edge counters of the Case~B encoder were found and corrected before this run. An earlier run without certificates gave the same answers with CaDiCaL~1.9.5. As a calibration, the split of Case~A applied to $K_{21}$ gave $94\,060$ unsatisfiable formulas, which reproves the known bound $R(C_4,C_4,K_4)\le21$, since $210-2\ex(21,C_4)=110$ forces a vertex of green degree eleven there.

Theorem~\ref{thm:main} follows, with the colouring of $K_{19}$ in Appendix~\ref{app:lower} for the lower bound. This proof uses only $\ex(20,C_4)=46$, Lemma~\ref{lem:lex}, the two catalogues and Computation~\ref{comp:sat}.

\subsection{Colourings of \texorpdfstring{$K_{19}$}{K19}}
The same encoding for $K_{19}$ has the splits $(7,0)$, $(6,1)$, $(5,2)$ and $(4,3)$, hence $75\,248$ cases. For Theorem~\ref{thm:k19} all solutions of all cases were enumerated, which took $137$ CPU hours. Only $53$ cases have solutions, all of them with split $(4,3)$. They have $428$ solutions in total, which form $48$ classes up to isomorphism and exchange of red and blue. The number of green edges lies between $92$ and $99$, the smallest green degree that occurs is eight, and the number of vertices of green degree eleven lies between $1$ and $12$. The colouring of Dybizba\'nski and Dzido is one of the $48$. For comparison, \citet{narvaez} had access to seven admissible colourings of $K_{19}$. We did not classify colourings of $K_{19}$ in which every green degree is at most ten.

Theorem~\ref{thm:k19} also contains Case~A. Take an admissible colouring of $K_{20}$ with a vertex $v_0$ of green degree eleven and delete a vertex that is neither $v_0$ nor one of its green neighbours. What remains is one of the $48$ colourings, and none of them extends. This enumeration has no certificates and uses the same encoding and the same catalogue as Case~A, so we do not count it as independent evidence.

\section{The one-root proof}\label{sec:oneroot}
The SAT proof leaves the search to a solver. This section replaces its Case~A by a search of our own that starts from a single root. It was found last, on 23 December. What it adds is a computation that takes about a tenth of the processor time, a search whose completeness is proved by a short argument, and a route that could be formalized in Lean (Section~\ref{sec:lean}). It needs Computation~\ref{comp:cores}, Corollary~\ref{cor:oneroot} and one search. No SAT solver is used. The two-root proof of Section~\ref{sec:tworoot} needs four roots and more structure, and less computing time.

The decomposition is the one used for the gluing in~\citet{mr} and for the embedding in~\citet{cfim}: a vertex, here a root $u$, its neighbourhood $X$ with a colouring from a complete list, and the remaining vertices. The remaining eight vertices are not taken from a list. They are added one at a time, each with every colouring of its edges to the vertices already placed that creates no forbidden subgraph. Such one-vertex extensions are used in~\citet{mr} for the step from $24$ to $25$ vertices, by \citet*{llr} for $R(C_4,K_9)$ and $R(C_4,K_{10})$, and as one of two strategies in~\citet[Section~5.5]{narvaez}. The pruning rests on two elementary bounds. No green degree exceeds eleven, which follows from $R(C_4,C_4,K_3)=12$~\citep{schulte,akm} and was used for the edge count in~\citet{xsr}, and two vertices have at most one common red and one common blue neighbour, which is~\eqref{eq:c4}. A proof of this kind consists of an argument and a run. The search explores a tree of partial colourings and discards most of them early. The argument shows that every admissible colouring of $K_{20}$ would survive along some branch, and the run reports that no branch reaches twenty vertices.

In outline: the colouring on $X$ is one of the $9\,408$ cores, in one of its two orientations, that is, as listed or with red and blue exchanged. Because no green degree exceeds eleven, the vertices of $X$ need many nongreen edges to the eight outer vertices (Lemma~\ref{lem:demand}). The possible stars on $X$ are listed by decreasing weight $\omega$, which measures how much of this demand a star can cover, and the outer vertex $v$ whose star comes first in the list is placed first, with $uv$ red. This gives $20\,446\,262$ starting positions. The other seven vertices follow one at a time. At each step Lemma~\ref{lem:need} provides sets of candidate stars of which at least one must occur, and the search branches on a smallest such set. Computation~\ref{comp:one} reports that no branch is completed. Compared with the SAT proof, a direct search takes the place of the solver. Compared with the two-root proof of Section~\ref{sec:tworoot}, one root takes the place of a pair of roots with its $154$ patterns. The statement of Computation~\ref{comp:one} is that of Case~A in Section~\ref{sec:sat}, so the certified formulas there confirm it. The search in~\citet{narvaez} has a similar shape: after one of the two roots is removed, the green graph on the other nineteen vertices is to be reconstructed from the neighbourhood of the remaining root. The search here works with all three colours from the start. The choice of $v$ uses the symmetry among the outer vertices: any of them can be taken first, so the one with the first star is. The row ordering of~\citet{cmps} uses the same symmetry in the SAT proof. In~\citet[Theorem~5.3]{narvaez} the first neighbourhood is restricted as well, there by the automorphisms of the graph on $X$. The required sets of the search below play a part comparable to that of the collapsing rules for intervals in~\citet{mr}, which end a branch before the gluing is complete. We do not know whether the weight $\omega$ or the required sets have been used before.

\subsection{Demand at a root}
Let $u$ be a root of an admissible colouring of $K_{20}$. Put $X=N_\GG(u)$ and $H=\GG[X]$, and let $Z$ be the set of the eight vertices outside $X\cup\{u\}$. The colouring on $X$ is a core of order eleven.

\begin{lemma}\label{lem:demand}
Every $x\in X$ has at least $d_H(x)-2$ nongreen neighbours in $Z$.
\end{lemma}
\begin{proof}
By~\eqref{eq:delta} the vertex $x$ has at most eleven green neighbours. One of them is $u$, and $d_H(x)$ of them lie in $X$. So at most $10-d_H(x)$ of the eight vertices of $Z$ are green neighbours of $x$.
\end{proof}

So the vertices of $X$ demand many nongreen edges to only eight vertices, while by~\eqref{eq:c4} two vertices have at most one common neighbour in each of the two colours. The search is organised around this demand. Give each $z\in Z$ the weight
\[
\omega(z)=\sum_{x\in X,\ xz\text{ not green}}\bigl(d_H(x)-2\bigr).
\]
The weight depends only on the colours of the edges from $z$ to $X$, that is, on the star of $z$ on $X$ in the sense of Section~\ref{sec:local}. So it can be computed for every possible star before any vertex of $Z$ is placed.

\subsection{The search}
Fix one labelled representative of each core in Computation~\ref{comp:cores}. List the legal stars on $X$ in order of decreasing weight, breaking ties once and for all. Write the list as $s_1,\dots,s_N$, and let $\tau$ interchange red and blue while fixing green. For the exchanged core use the list $\tau s_1,\dots,\tau s_N$ in this order, with the same vertex labels. This convention also applies when the core is isomorphic to its exchange. It is needed in the next step: if the stars of the exchanged core were ordered afresh, the exchange could bring the star of another vertex to the front.

Consider an admissible colouring of $K_{20}$ with root $u$ whose colouring on $X$ is this core or its exchange, with these labels. We call it a \emph{completion}. Let $i$ be the least index of a star occurring on $X$ at a vertex of $Z$, and choose such a vertex $v$. The edge $uv$ is not green. If it is blue, apply $\tau$ to the entire colouring. All indices are preserved, so $v$ still has index $i$, and $uv$ is now red. We therefore try both orientations of each core and every index $i$ for $v$, and prescribe that $uv$ is red. Every other vertex of $Z$ must have index at least $i$ on $X$. Equality is allowed. Both C++ programs described below break ties by the red set and the blue set of a star, read as a pair of binary numbers, with the smaller pair first. In the exchanged orientation they compare the two sets in the opposite order, which is the convention above.

The other seven vertices are added one at a time. Let $P$ be the set of vertices placed so far, and let $m$ vertices be missing. For $w\in P$ and $q\in P\setminus\{w\}$ put
\[
\operatorname{need}(w)=d_{\GG[P]}(w)+m-11,\qquad \operatorname{cap}(w,q)=2-c_{\RR[P]}(w,q)-c_{\BB[P]}(w,q).
\]
The number $\operatorname{need}(w)$ is a lower bound for the number of missing vertices that must be joined to $w$ by a nongreen edge, because by~\eqref{eq:delta} the vertex $w$ has at most eleven green neighbours in the whole colouring. If it is not positive, it gives no condition. The number $\operatorname{cap}(w,q)$ is an upper bound for the number of missing vertices that are joined to $w$ and to $q$ in the same nongreen colour: by~\eqref{eq:c4} the two vertices have at most one common red and at most one common blue neighbour, and those already in $P$ are subtracted.

\begin{lemma}\label{lem:need}
Let $w\in P$.
\begin{enumerate}
\item At least $\operatorname{need}(w)$ of the missing vertices are joined to $w$ by a nongreen edge.
\item Let $M\subseteq P\setminus\{w\}$. At least $\operatorname{need}(w)-\sum_{q\in M}\operatorname{cap}(w,q)$ of the missing vertices $y$ are joined to $w$ in a nongreen colour in which $y$ is joined to no vertex of $M$.
\item Let $w\in Z$ and $w\ne v$. Then the number of missing vertices joined to $w$ by a nongreen edge is at most
\[
\operatorname{cap}(w,u)+\operatorname{cap}(w,v)+\operatorname{cap}(u,v)+11-d_{\GG[P]}(v).
\]
\end{enumerate}
\end{lemma}
\begin{proof}
(i) At most $11-d_{\GG[P]}(w)$ of the $m$ missing vertices are green neighbours of $w$. (ii) A missing vertex joined in red to both $w$ and $q$ is a common red neighbour of the two, and by~\eqref{eq:c4} they have at most one in the whole colouring. The same holds in blue. So at most $\operatorname{cap}(w,q)$ of the missing vertices have the same nongreen colour to $w$ and to $q$. (iii) For distinct $a,b\in P$ let $S(a,b)$ be the set of the missing vertices that are joined to $a$ and to $b$ in the same nongreen colour. As in~(ii), $|S(a,b)|\le\operatorname{cap}(a,b)$. Let $y$ be missing and let $wy$ be nongreen. Then $uy$ is nongreen as well, because $u$ is green only to $X$. If $vy$ is green, then $y$ is one of the at most $11-d_{\GG[P]}(v)$ missing green neighbours of $v$. Otherwise two of the edges $wy$, $uy$, $vy$ have the same nongreen colour, and $y$ lies in $S(w,u)\cup S(w,v)\cup S(u,v)$. The sum of the four bounds is the bound of~(iii).
\end{proof}

A \emph{node} of the search consists of the colouring on $P$ and an ordered list of candidate stars on $P$. Each candidate has a nongreen edge to $u$, restricts on $X$ to a star of index at least $i$, is legal on $P$ and respects the bound~\eqref{eq:delta}. At the starting node $P=X\cup\{u,v\}$, and the list contains all such candidates. Its order is arbitrary and need not follow the order of $s_1,\dots,s_N$. No pattern of colours at $u$ and $v$ is fixed in advance. A completion is \emph{represented} at a node if it extends the colouring on $P$ and the star on $P$ of every missing vertex is in the list. By the choice of $v$, every completion is represented at the starting node that belongs to its orientation and to the index $i$, after an exchange of red and blue if necessary.

Call a set of candidates \emph{required} if every completion represented at the node has a missing vertex whose star on $P$ belongs to the set. Lemma~\ref{lem:need} gives required sets when $m>0$. By part~(i) the candidates that are nongreen at $w$ form a required set if $\operatorname{need}(w)\ge1$. By part~(ii) so do those among them that are joined to no vertex of $M$ in their colour at $w$, as long as the lower bound there is at least one. By part~(iii) the candidates that are green at $w$ form a required set if the upper bound there is smaller than $m$. Part~(i) with $w=u$ gives the whole list, because $\operatorname{need}(u)=m$. If a required set is empty, then no completion is represented at the node, and the branch ends.

The search takes a smallest one of the required sets that it has tested and tries its members in the order of the list. In the branch that places a candidate $s$ as the star of a new vertex, only the members of the chosen set that precede $s$ are discarded before the list is updated. The candidate $s$ itself is kept, since another missing vertex may have the same star on $P$. Every candidate that is kept is then extended by each colour of its edge to the new vertex that Lemma~\ref{lem:join} and the bound~\eqref{eq:delta} allow.

No completion is lost. To see this, fix a completion that is represented at a node with $m>0$. Take the first member $s$ of the chosen set that is the star on $P$ of a missing vertex of this completion, and place that vertex. None of the discarded members occurs in the completion. For every other missing vertex its actual edge to the new vertex passes the test of the extension. Hence the completion is represented at the resulting child, and by induction on $m$ the search reaches it. The search of Section~\ref{sec:glue} rests on the same argument, with classes in place of required sets. The choice of a smallest set matters for the running time only.

\begin{computation}\label{comp:one}
The search was run for all $9\,408$ cores of Computation~\ref{comp:cores} in both orientations. It starts from $20\,446\,262$ pairs of an oriented core and a star for $v$, and it finds no admissible colouring of $K_{20}$.
\end{computation}

\begin{proof}[One-root proof of Theorem~\ref{thm:main}]
An admissible colouring of $K_{20}$ has a root $u$ by Corollary~\ref{cor:oneroot}. The colouring on its green neighbourhood is one of the listed cores, up to relabelling and exchange of red and blue. By the convention for the two lists it is represented at a starting node in one of the two orientations, after an exchange of red and blue if necessary. By the induction above the search reaches all twenty vertices, contrary to Computation~\ref{comp:one}. The colouring of $K_{19}$ in Appendix~\ref{app:lower} gives the lower bound.
\end{proof}

This proof rests on Computations~\ref{comp:cores}, \ref{comp:dense} and~\ref{comp:one}.

\begin{table}[ht]
\centering
\begin{tabular}{rrr}
\toprule
vertices placed after $v$&order&partial colourings\\ \midrule
1&14&1\,254\,732\,225\\ 2&15&2\,628\,282\,735\\ 3&16&11\,574\,158\\ 4&17&974\\ 5&18&0\\ \bottomrule
\end{tabular}
\medskip
\caption{Partial colourings in the run of Computation~\ref{comp:one} that pass the tests of parts~(i) and~(ii) of Lemma~\ref{lem:need}, counted with repetitions.}\label{tab:depth}
\end{table}

Table~\ref{tab:depth} counts partial colourings with multiplicity in the run of Computation~\ref{comp:one}. A partial colouring is counted when it has passed the tests of parts~(i) and~(ii) of Lemma~\ref{lem:need} after the placement of its last vertex. Part~(iii) is applied to it only when it is expanded. The counts for orders $14$ to $17$ can depend on choices that the description above leaves open: the order of tied stars, the order of the candidates in the list, the choice among equally small required sets, and the sets $M$ that are tested. In this run the candidates are kept in the order in which they are generated, and of several smallest required sets the first one found is taken. The program \texttt{one\_root.cpp} fixes the details. Another implementation of the same search need not reproduce these counts. Computation~\ref{comp:one} concerns only the number of starting pairs and the absence of a completion.

Table~\ref{tab:depth} shows where the search ends. No branch gets beyond $17$ vertices. This does not mean that a colouring of $K_{17}$ with a root cannot be extended, since admissible colourings of $K_{19}$ with a root exist. The search fails earlier because it also tests the demand of the missing vertices. In $K_{19}$ there are only seven vertices outside $X\cup\{u\}$, and the demand of Lemma~\ref{lem:demand} falls to $d_H(x)-3$.

\subsection{Checks}
The program is written in C++. It tests part~(ii) of Lemma~\ref{lem:need} for sets $M$ of at most three vertices. The run of Computation~\ref{comp:one} took $11.3$ hours of processor time in $1\,176$ parts. The number of starting pairs agrees with the number of legal stars counted by the second implementation of the gluing search of the two-root proof (Section~\ref{sec:evidence}). As a control the same program was run for $K_{19}$ on the $48$ cores that occur at a root of the colourings of Theorem~\ref{thm:k19}. Here cores are counted up to relabelling and exchange of red and blue, and separately from the colourings. The $48$ colourings have $383$ roots, $36$ of the $48$ cores occur in more than one colouring, and all colourings but one contribute more than one core. That both numbers are $48$ is a coincidence. A separate program predicted from these colourings how many completions the search must find for each core, $428$ in all, with the same convention for ties. The search found exactly these numbers, and every completion passed a direct test of admissibility.

A second program, written from the text of this section, also found no admissible colouring of $K_{20}$.\footnote{The search was then programmed a second time from the text of this section, by the same AI system and on 25~December. The second program reads the same list of cores. Like the first it takes whole rows of colours to the vertices already placed as candidates. It uses parts~(i) and~(ii) of Lemma~\ref{lem:need}, the second with a single vertex $q$, and not part~(iii). It breaks ties between stars as the first program does. In addition it ends a branch when the missing vertices cannot have enough weight: each of them has weight at most $\omega(v)$, and part~(i) for the vertices of $X$ bounds their total weight from below. Over all $9\,408$ cores in both orientations it starts from the same $20\,446\,262$ pairs, and it finds no admissible colouring of $K_{20}$. Apart from the test on the weights its tests are weaker than those of the first program, and it goes further: it visits $4.3\cdot10^{10}$ partial colourings, of which $1\,599$ have $18$ vertices and none has $19$. The run took $59.5$ hours of processor time in $376$ parts, on six processes of a laptop on which other computations ran at the same time. As a control the program was run for $K_{19}$ at each of the $383$ roots of the $48$ colourings of Theorem~\ref{thm:k19}, and it found the colouring in all $383$ cases. For this control the lists of stars were thinned, with the stars of the colouring kept, to shorten the running time. A first version of the second program read the pairs of the core file in the wrong order. Its runs are invalid and are not used here.}

Neither program produces certificates. The statement of Computation~\ref{comp:one}, however, has a certified proof of another kind. Case~A of Section~\ref{sec:sat} fixes the core at one root and refutes every case with a checked proof, so the $94\,060$ formulas of that case show by themselves that no admissible colouring of $K_{20}$ has a root. Together with Corollary~\ref{cor:oneroot} they give Theorem~\ref{thm:main}. What the search of this section adds is a computation that is about ten times shorter and a route that could be formalized. The formal proof along this route is described in Section~\ref{sec:leanone}.

\section{The two-root proof}\label{sec:tworoot}
This proof uses the most structure. Where the two proofs before it work with one root, it shows that there are at least four roots and that two of them have a large common green neighbourhood and balanced red and blue degrees. This costs four computations beyond those of Section~\ref{sec:prelim}, where each of the other two proofs has one, but the searches are small: the whole proof takes a few hours of processor time. Its structural results are Propositions~\ref{prop:four}, \ref{prop:overlap} and~\ref{prop:pair}. The proof continues from Section~\ref{sec:prelim}. It builds on three bodies of earlier work. The first is extremal: the values of $\ex(n,C_4)$ and the extremal graphs of \citet*{cfs}, the value $R(C_4,C_4,K_3)=12$ \citep{schulte,akm}, and the edge count by which \citet*{xsr} combined the two. The second is the gluing method of \citet{mr}. In their proof of $R(4,5)=25$ the neighbourhood of a vertex and the graph on the other vertices are taken from complete catalogues, and a search finds all ways to join the two parts. \citet{angmck} extended the method to two adjacent vertices, whose neighbourhoods are glued along their intersection, and obtained $R(5,5)\le48$. For the present number \citet[Chapter~5]{narvaez} starts from two roots that are not joined in green. The search described there removes one of them and reconstructs the green graph on the other nineteen vertices from the neighbourhood of the second root, with feasible neighbourhoods that the thesis compares with the feasible cones of~\citet{mr}, and it tests at the end whether the nongreen edges split into two $C_4$-free graphs. Only a fraction of it was completed. The third body of work is the use of SAT solvers for Ramsey problems in which part of the colouring is prescribed, as in~\citet{cfim}. A proof of this kind is indirect. One shows that a hypothetical admissible colouring of $K_{20}$ contains one of finitely many configurations. Each configuration prescribes part of the colouring, and a search shows that no prescribed part extends to all twenty vertices. The effort goes into keeping the list of configurations short and the prescribed parts large.

In outline, the proof runs as follows. It starts from the results of Section~\ref{sec:prelim}: the rule for the colour of an edge between two new vertices (Lemma~\ref{lem:join}), the $9\,408$ cores of order eleven, the bound eleven on the green degrees, the lists of dense $C_4$-free graphs on $20$ vertices and the existence of a root. Section~\ref{sec:roots} shows by a search with the red graph prescribed that the red and the blue graph have at most $44$ edges each, so that there are at least four roots. Section~\ref{sec:overlap} shows, by counting green incidences and with $2\,173$ SAT instances, that some two roots have at least seven common green neighbours, and Section~\ref{sec:balanced} that such a pair can be chosen with balanced red and blue degrees. Section~\ref{sec:decomp} describes the $154$ patterns of edges at such a pair, and Sections~\ref{sec:glue}--\ref{sec:end} exclude every pattern by a search that starts from the core at one root and adds the remaining vertices one at a time. The closest precedents are~\citet{angmck} and~\citet{narvaez}. As in~\citet{angmck}, the neighbourhoods of two vertices overlap. There the two vertices are adjacent, both neighbourhoods are taken from the catalogue, and the edges between them are found by two programs, one of which extends the interval method of~\citet{mr}. Here the two roots are not joined in green, their neighbourhoods share at least seven of eleven vertices, and only the first neighbourhood is taken from the catalogue. The at most four missing vertices of the second, and then the other vertices, are added one at a time and tested against what is already there. Compared with~\citet{narvaez}, the present proof works with all three colours from the start, and it reduces the problem to pairs of roots with large overlap and balanced degrees before any gluing. The list of $575$ possible green graphs on the neighbourhood of a root in~\citet{narvaez} agrees in number with Computation~\ref{comp:cores}. That two roots are not joined in green is~\citet[Theorem~5.1]{narvaez}. Its proof there has a gap, see Remark~\ref{rem:narvaez}, and we derive the statement from Proposition~\ref{prop:four}.

\subsection{At least four roots}\label{sec:roots}\label{sec:fixed}
Let $t$ be the number of roots in a hypothetical admissible colouring of $K_{20}$. By Corollary~\ref{cor:oneroot} we have $t\ge1$, and we now use a root in a further search. Since the corollary does not depend on that search, the argument is not circular.

Fix a $C_4$-free graph $F$ on $20$ vertices and suppose that its edges are exactly the red edges. Fix also a proposed root $u$. Choose eleven red non-neighbours of $u$ as its green neighbourhood $X$. The remaining edges at $u$ are red if they belong to $F$ and blue otherwise. Enumerate all ways to colour the non-edges of $F[X]$ in blue and green without a blue four-cycle or a green triangle. This gives a coloured set $D=X\cup\{u\}$. For every other vertex $y$ only its blue set $S_y\subseteq D\setminus N_F(y)$ is variable. We list all legal choices with the prescribed colour of $uy$. When a vertex is placed, Lemma~\ref{lem:join} updates the lists of the others. Choices that force a green degree above eleven are rejected, and we recurse on a vertex with a shortest list. By Lemma~\ref{lem:join} and induction, every admissible completion survives as one of the choices at each step.

\begin{computation}\label{comp:fixed}
For the $17$ graphs with at least $45$ edges from Computation~\ref{comp:dense}, no choice of $u$, $X$ and colouring of $D$ extends to an admissible colouring of $K_{20}$ with red graph $F$.
\end{computation}
The coloured sets $D$ were generated in two ways. The first run matches the cores of Computation~\ref{comp:cores} to $F[X]$ and removes equivalent choices, which leaves $653\,995$ starting positions. The second colours the non-edges of $F[X]$ directly for all labelled choices of $u$ and $X$, which gives $2\,009\,594$. Both use the same extension routine.

\begin{proposition}\label{prop:four}
In an admissible colouring of $K_{20}$ we have $e(\RR),e(\BB)\le44$, $e(\GG)\ge102$ and $t\ge4$. If $t=4$, then every other vertex has green degree ten.
\end{proposition}
\begin{proof}
By Corollary~\ref{cor:oneroot} there is a root, so Computation~\ref{comp:fixed} excludes $e(\RR)\ge45$. By symmetry $e(\BB)\le44$. By Computation~\ref{comp:cores}, in the form~\eqref{eq:delta}, every green degree is at most eleven. Therefore
\begin{equation}\label{eq:count}
204\le2(190-e(\RR)-e(\BB))=2e(\GG)\le11t+10(20-t)=200+t,
\end{equation}
which gives $t\ge4$, with equality throughout if $t=4$.
\end{proof}

Among four roots some two are not joined in green, because $\GG$ contains no $K_4$. This is the statement of~\citet[Theorem~5.1]{narvaez}.

\begin{remark}\label{rem:narvaez}
The proof of that theorem in~\citet{narvaez} has a gap, so we do not use it. It assumes $t\le3$ and states that Lemma~4.4 of~\citet{cfs} guarantees a vertex of green degree four. This would give $2e(\GG)\le4+11t+10(19-t)\le197$, hence $e(\GG)\le98$, so that both other graphs would have $46$ edges. But the cited lemma says that a graph on $n$ vertices \emph{without a four-cycle} has minimum degree at most $\tfrac12(1+\sqrt{4n-3})$, which is less than five for $n=20$. It applies to the red and to the blue graph, but not to the green graph, which has at least $98>\ex(20,C_4)$ edges and therefore contains a $C_4$. The same inference fails for $n=19$, where the bound is also less than five: the colouring of $K_{19}$ in Appendix~\ref{app:lower} has no green degree below nine.

In fact, if $t\le3$, there is no vertex of green degree at most four. Without the disputed step one only has $2e(\GG)\le200+t$, hence $e(\GG)\le101$ and $e(\RR),e(\BB)\ge190-101-46=43$. A vertex of green degree at most four would have $d\ge8$ neighbours in one of the other colours, say red. By~\eqref{eq:c4} these span at most $\floor{d/2}$ red edges, and each of the remaining $19-d$ vertices has at most one red neighbour among them. So $e(\RR)\le19+\floor{d/2}+\ex(19-d,C_4)$. This is $41$ for $d=8$ and does not increase with $d$, a contradiction. The gap therefore cannot be closed by proving the disputed step separately, unless this already refutes $t\le3$. The theorem itself is correct by Proposition~\ref{prop:four}.
\end{remark}

\subsection{Overlap of two roots}\label{sec:overlap}
For roots $u,v$ write $h(u,v)=c_\GG(u,v)$. We look for a pair with $h(u,v)\ge7$. By Lemma~\ref{lem:r6} its joining edge is then not green. Later we discard some roots, so the statement concerns a designated set of roots.

\begin{proposition}\label{prop:overlap}
Consider an admissible colouring of $K_{20}$. If there are exactly four roots, some two of them have overlap at least seven. In any set of five roots, some two have overlap at least seven, even if there are further roots.
\end{proposition}

\subsubsection{Incidence counts}
Let $T$ be a set of $k$ designated roots and $H=\GG[T]$. For each of the $20$ vertices $z$, including those in $T$, we call $M_z=N_\GG(z)\cap T$ the \emph{mask} of $z$. It records which designated roots are joined to $z$ in green. For $I\subseteq T$ let $n_I$ be the number of vertices with mask $I$, and let $n^*_j=\sum_{|I|=j}n_I$ be the number of vertices whose mask has $j$ elements. Then
\begin{equation}\label{eq:inc}
\sum_I n_I=20,\qquad\sum_{I\ni i}n_I=11\ (i\in T),\qquad\sum_{I\supseteq\{i,j\}}n_I=h(i,j)\ (i\ne j).
\end{equation}
Suppose all overlaps are at most six. By Lemma~\ref{lem:r6} we have $h(i,j)\le5$ if $ij\in E(H)$. A mask cannot contain a triangle of $H$, since $\GG$ contains no $K_4$, and for the same reason $H$ contains no $K_4$. The mask of a root $i\in T$ is its neighbourhood $N_H(i)$, so $n_I$ is at least the number of $i\in T$ with $N_H(i)=I$. It can be larger, because vertices outside $T$ may have the same mask.

Let $k=4$. By~\eqref{eq:inc} we have $\sum_jn^*_j=20$ and $\sum_jjn^*_j=4\cdot11=44$. A vertex whose mask has $j$ elements is counted in $\binom j2$ of the overlaps, so the sum of the six overlaps is $\sum_j\binom j2n^*_j$. We write $\binom j2=2j-3+\tfrac12(j-2)(j-3)$. The last term is $3,1,0,0,1$ for $j=0,\dots,4$, and the other two contribute $2\cdot44-3\cdot20=28$. Of the six overlaps, $e(H)$ are at most five and the others at most six. Hence
\begin{equation}\label{eq:excess}
\sum_{\{i,j\}\subseteq T}h(i,j)=28+3n^*_0+n^*_1+n^*_4\le36-e(H).
\end{equation}
So $3n^*_0+n^*_1+n^*_4\le8$, and the enumeration is small (exactly $72$ triples $(n^*_0,n^*_1,n^*_4)$ of non-negative integers satisfy this inequality, which bounds the number of triples that occur, but not the number of systems, since a system also consists of $H$ and of the numbers for the masks with two and three elements). For every $K_4$-free graph $H$ on four vertices we enumerate $n^*_0$, $n^*_4$ and the numbers $n_I$ of the four masks with one element within~\eqref{eq:excess}. Subtracting twice the first of the two sums from the second gives the number of vertices whose mask has three elements, $n^*_3=4+2n^*_0+n^*_1-2n^*_4$. We distribute these among the four possible masks and solve~\eqref{eq:inc} for the numbers $n_I$ of the six masks with two elements. Systems are taken up to $\Aut(H)$.

\subsubsection{Five or more roots}
If there are more than four roots, the vertices outside $T$ need not have green degree ten, as they do by Proposition~\ref{prop:four} when there are exactly four roots, so the four-root systems do not suffice. We then designate five of the roots; any further roots are treated like the other vertices.

Let a system for four roots $T$ be given, that is, a graph $H$ and the numbers $n_I$. It lists the masks of all $20$ vertices with multiplicity. To designate a fifth root $w$, remove the masks of the four old roots from this list, choose one of the remaining masks as the mask $Z$ of $w$, and remove one copy of it. If $m_I$ vertices with mask $I$ remain, let $b_I$ of them be joined to $w$ in green. We enumerate all integers with
\begin{equation}\label{eq:fifth}
0\le b_I\le m_I,\quad\sum_Ib_I=11-|Z|,\quad|Z\cap N_H(i)|+\sum_{I\ni i}b_I\le6-\mathbf 1_{\{i\in Z\}}\ (i\in T),
\end{equation}
where $b_I=0$ if $I\cap Z$ contains an edge of $H$. Systems are taken up to permutation of the five roots. Deleting one of five designated roots leaves a permitted system on four, so every five-root system arises in this way.

\begin{table}[ht]
\centering
\begin{tabular}{lrrrrrrr}
\toprule
Edges of $H$&2&3&4&5&6&7&Total\\ \midrule
Four designated roots&21&149&136&6&0&0&312\\
Five designated roots&0&0&71&1\,236&545&9&1\,861\\ \bottomrule
\end{tabular}
\medskip
\caption{Incidence systems with all overlaps at most six. Other edge counts do not occur.}\label{tab:inc}
\end{table}

\subsubsection{Completions}
For each system in Table~\ref{tab:inc} a propositional formula states that a completion exists.\footnote{\label{fn:overlap}In detail: with the variables $x^c_{ab}$ of footnote~\ref{fn:sat}, the formula consists of the first four lines there and of the following conditions.
\begin{alignat*}{3}
&x^\GG_{ij}\ \text{ if }ij\in E(H),\quad\neg x^\GG_{ij}\ \text{ otherwise}
 &\ \ &\forall\,\{i,j\}\subseteq T&\ \ &\text{(graph $H$)}\\
&x^\GG_{iz}\ \text{ if }i\in M_z,\quad\neg x^\GG_{iz}\ \text{ otherwise}
 &&\forall\,i\in T,\ \forall\,z\in V\setminus T&&\text{(masks $M_z$)}\\
&\textstyle\sum_{y\notin T\cup\{z\}}x^\GG_{zy}=10-|M_z|
 &&\forall\,z\in V\setminus T,\text{ if }k=4&&\text{(degree ten)}\\
&\textstyle\sum_{y\notin T\cup\{z\}}x^\GG_{zy}\le11-|M_z|
 &&\forall\,z\in V\setminus T,\text{ if }k=5&&\text{(degree bound)}
\end{alignat*}
The two degree conditions are written as clauses with auxiliary variables. A satisfying assignment is an admissible colouring of $K_{20}$ that realises the system, and conversely.} It has a variable for every edge and colour, exactly one of which is true per edge. For every four vertices one clause forbids a green $K_4$ and six clauses forbid the red and blue four-cycles. Together these are $4\binom{20}2+7\binom{20}4=34\,675$ clauses. The green incidences with the designated roots are prescribed. For four roots every other vertex has green degree ten by Proposition~\ref{prop:four}, and for five roots every other vertex has green degree at most eleven. One may also fix one nongreen edge between designated roots as red, and order vertices with equal masks by their rows in the colour matrix (compare Lemma~\ref{lem:lex}).

\begin{computation}\label{comp:overlap}
All $312$ four-root formulas and all $1\,861$ five-root formulas are unsatisfiable.
\end{computation}
\begin{proof}[Proof of Proposition~\ref{prop:overlap}]
A counterexample would give one of the systems in Table~\ref{tab:inc} and satisfy its formula.
\end{proof}

\subsection{Balanced roots}\label{sec:balanced}
A root has eight nongreen edges. We call it \emph{balanced} if it has between three and five edges of each nongreen colour. For $F\in\{\RR,\BB\}$ let $k_F$ be the number of roots with $d_F\le2$, and let $\mu_F=44-e(F)$. The two kinds of unbalanced root are disjoint. Keeping the deficits in~\eqref{eq:count} gives
\begin{equation}\label{eq:deficit}
t\ge4+2(\mu_\RR+\mu_\BB).
\end{equation}

\begin{lemma}\label{lem:balance}
If $k_F>0$, then $2\mu_F>k_F$.
\end{lemma}
\begin{proof}
Let $F=\RR$ and $k=k_\RR$. Each of the $k$ roots has at least six blue neighbours and so accounts for at least $15$ pairs of blue neighbours. By~\eqref{eq:c4} no pair is counted twice, so $15k\le190$ and $k\le12$.

Let $k\ge3$. Deleting $s=\min(k,8)$ of these roots removes at most $2s$ red edges, so $e(\RR)\le2s+\ex(20-s,C_4)$. This gives
\begin{center}
\begin{tabular}{lrrrrrr}
\toprule
$s$&3&4&5&6&7&8\\ \midrule
$\ex(20-s,C_4)$&36&33&30&27&24&21\\
upper bound on $e(\RR)$&42&41&40&39&38&37\\
lower bound on $2\mu_\RR$&4&6&8&10&12&14\\ \bottomrule
\end{tabular}
\end{center}
For $3\le k\le8$ the last row exceeds $k=s$. For $8\le k\le12$ the column $s=8$ gives $2\mu_\RR\ge14>k$.

Let $k=1$. The claim can fail only if $e(\RR)=44$. Since $\ex(19,C_4)=42$, the vertex then has red degree exactly two, and deleting it leaves an extremal graph of order $19$. Let $k=2$. Since $\ex(18,C_4)=39$, we have $e(\RR)\le43$, and the claim can fail only for $e(\RR)=43$. In that case both vertices have red degree two, they are not adjacent in red, and deleting them leaves the unique extremal graph of order $18$. Computation~\ref{comp:low} excludes both cases.
\end{proof}

\begin{computation}\label{comp:low}
Adding a vertex of degree two to an extremal graph of order $19$ without creating a four-cycle gives $31$ graphs up to isomorphism. The extremal graph of order $18$ has $18$ pairs of vertices without a common neighbour. Adding two non-adjacent vertices joined to two different such pairs gives $21$ graphs among the $\binom{18}2=153$ choices. None of these $52$ graphs is the red graph of an admissible colouring of $K_{20}$ in which a designated added vertex is a root.
\end{computation}
This is the search of Section~\ref{sec:fixed}. In the two-vertex case both added vertices would be roots, and it is safe to require this of only one. The two ways of generating starting positions gave $1\,558\,656$ and $2\,388\,034$ of them.

\begin{proposition}\label{prop:pair}
An admissible colouring of $K_{20}$ has two balanced roots $u,v$ with $h(u,v)\ge7$ such that $uv$ is not green.
\end{proposition}
\begin{proof}
If some root is unbalanced, then~\eqref{eq:deficit} and Lemma~\ref{lem:balance} give $t-k_\RR-k_\BB\ge5$, and we apply Proposition~\ref{prop:overlap} to five balanced roots. If all roots are balanced, we apply it to all four roots if $t=4$, and to any five of them otherwise. By Lemma~\ref{lem:r6} the edge $uv$ is not green.
\end{proof}

\subsection{The two-root decomposition}\label{sec:decomp}
Take $u,v$ as in Proposition~\ref{prop:pair} and exchange red and blue if necessary so that $uv$ is red. Put
\[
X=N_\GG(u),\quad Y=N_\GG(v),\quad S=X\cap Y,\quad h=|S|,\quad A=X\setminus S,\quad D=Y\setminus S,
\]
and let $W$ be the set of the remaining vertices other than $u,v$. Then
\begin{equation}\label{eq:sizes}
|A|=|D|=11-h=:d,\qquad|W|=h-4,\qquad7\le h\le11.
\end{equation}

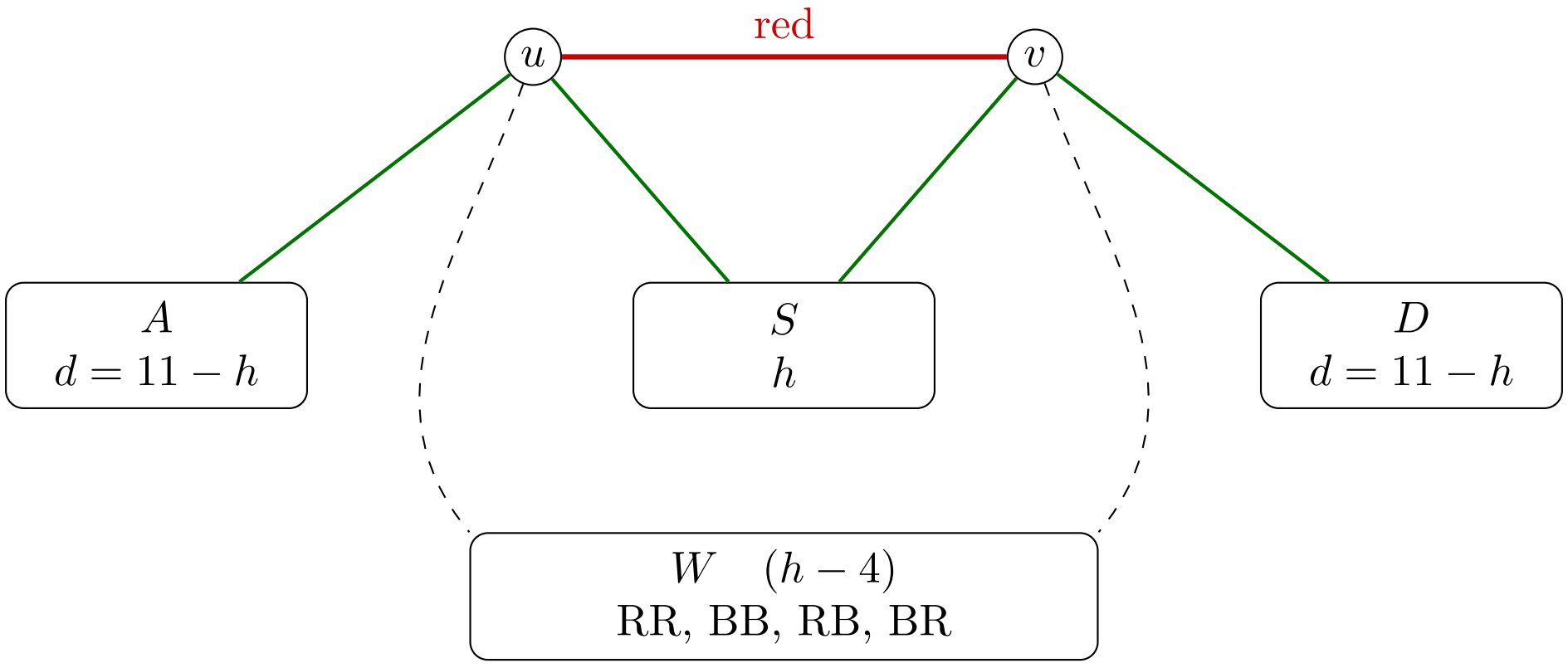
\begin{figure}[ht]
\centering
\begin{tikzpicture}[every node/.style={font=\small},box/.style={draw,rounded corners,minimum width=24mm,minimum height=10mm,align=center}]
\node[circle,draw,inner sep=2pt] (u) at (-2,2.3) {$u$};\node[circle,draw,inner sep=2pt] (v) at (2,2.3) {$v$};
\node[box] (A) at (-5,0) {$A$\\$d=11-h$};\node[box] (S) at (0,0) {$S$\\$h$};\node[box] (D) at (5,0) {$D$\\$d=11-h$};
\node[box,minimum width=50mm] (W) at (0,-2) {$W$\quad($h-4$)\\RR, BB, RB, BR};
\draw[red!80!black,very thick] (u)--node[above]{red}(v);
\draw[green!45!black,thick] (u)--(A) (u)--(S) (v)--(S) (v)--(D);
\draw[dashed] (u) to[out=250,in=130] (W.north west);\draw[dashed] (v) to[out=290,in=50] (W.north east);
\end{tikzpicture}
\caption{The decomposition at two roots. Solid lines to the boxes are green, dashed lines are not green. The nongreen connections between $v$ and $A$ and between $u$ and $D$ are not drawn.}\label{fig:decomp}
\end{figure}

Let $a$ be the number of red edges from $v$ to $A$ and $b$ the number of red edges from $u$ to $D$. Classify the vertices of $W$ by the colours of their edges to $u$ and $v$, in this order, and let $r,s,p,q$ be the numbers of vertices of types RR, BB, RB and BR. By~\eqref{eq:c4} we have $r,s\le1$. The conditions are
\begin{equation}\label{eq:pattern}
\begin{gathered}
0\le a,b\le d,\quad r,s\in\{0,1\},\quad p,q\ge0,\quad r+s+p+q=h-4,\\
3\le1+b+r+p\le5,\qquad3\le1+a+r+q\le5.
\end{gathered}
\end{equation}
The second line says that $u$ and $v$ are balanced. Exchanging $u$ and $v$ maps $(a,b,r,s,p,q)$ to $(b,a,r,s,q,p)$, and we keep one tuple from each pair.

\begin{table}[ht]
\centering
\begin{tabular}{rrrrrr}
\toprule
&&&\multicolumn{2}{c}{6-tuples $(a,b,r,s,p,q)$}&\\ \cmidrule(lr){4-5}
$h$&$d$&$|W|$&without balance&balanced&triples $(h,a,b)$\\ \midrule
7&4&3&155&51&13\\ 8&3&4&132&48&9\\ 9&2&5&93&33&6\\ 10&1&6&50&17&3\\ 11&0&7&15&5&1\\ \midrule
&&Total&445&154&32\\ \bottomrule
\end{tabular}
\medskip
\caption{Incidence patterns at two roots, up to exchange of the roots.}\label{tab:patterns}
\end{table}

\subsection{Gluing along the common neighbourhood}\label{sec:glue}
One could choose two cores, match them on $S$ and then colour the edges between $A$ and $D$. The number of matches is very large. The search therefore starts from the core on $X$ and adds the vertices of $D$ one at a time, so that every partial second core is tested against the cross edges it already has.

\begin{lemma}\label{lem:cross}
Every vertex of $D$ has a green neighbour in $A$, and conversely. In particular, for $h=10$ the edge between $A$ and $D$ is green.
\end{lemma}
\begin{proof}
Suppose $y\in D$ has no green neighbour in $A$. Then all its green neighbours in $X$ lie in $S$. They are independent in green, because $S\cup\{y\}\subseteq Y$ and $\GG[Y]$ is triangle-free. So $X\cup\{y\}$ carries a core of order twelve, contrary to Computation~\ref{comp:cores}. The converse is symmetric.
\end{proof}

\subsubsection{The search for one pattern}\label{sec:search}
\begin{enumerate}
\item Take every core on $X$ in both red--blue orientations. Both are needed, since the choice of red for $uv$ has used the colour symmetry. Add $u$ with eleven green edges.
\item Generate the legal stars on $X$, that is, all assignments of colours to the eleven edges from a new vertex to $X$ that are legal in the sense of Section~\ref{sec:local}. For $v$ keep those with $h$ green and $a$ red edges to $X$. The green set of the star is $S$. Colour $uv$ red.
\item Add $D$. Its vertices are green to $v$, and $b$ of them are red and $d-b$ blue to $u$. Their possible stars on $X$ are restricted by Lemma~\ref{lem:join} applied to the prescribed edges at $u$ and $v$. Place them one by one and colour all edges inside $D$ and between $D$ and $A$.
\item Generate the legal stars on the resulting $24-h$ vertices for the four classes of $W$, with the prescribed colours at $u$ and $v$, and place $W$ in the same way.
\end{enumerate}

\subsubsection{Order within a class}
The vertices still to be placed fall into six classes: the vertices of $D$ that are red to $u$, the vertices of $D$ that are blue to $u$, and the four types RR, BB, RB and BR of $W$. The vertices of a class have the same prescribed colours at $u$ and $v$. For every class with vertices still to be placed we keep the number of missing vertices and a list of possible stars. We choose a class with a shortest list and try each candidate $x$ in it. Lemma~\ref{lem:join} updates all other candidates, giving one enlarged star for every possible colour of the new edge. In the chosen class we may drop the candidates that precede $x$ in the current list, while keeping $x$ itself for further vertices with the same star. Indeed, given a completion, the missing vertices of the class can be permuted so that the first one has the least list index among those used. The other stars of the completion survive the restriction and, with their actual edge colours, the joining test. The same argument applies after each enlargement, so no completion is lost.

\subsection{Forced green edges for large overlap}\label{sec:large}
Let $P$ and $Q$ be the classes RB and BR of $W$. For $h\ge10$ most of the branching happens in $W$, and the following lemma provides a better order.

\begin{lemma}\label{lem:pq}
All edges between $P$ and $Q$ are green except for a matching, which may be empty. A vertex of type RR is joined in green to all but at most one vertex of $P$ and to all but at most one vertex of $Q$.
\end{lemma}
\begin{proof}
Let $x\in P$ and $y\in Q$. If $xy$ were red, then $x,u,v,y$ would form a red four-cycle. So nongreen edges between $P$ and $Q$ are blue. All vertices of $P$ are blue to $v$, so by~\eqref{eq:c4} no other vertex has two blue neighbours in $P$. Likewise no vertex other than $u$ has two blue neighbours in $Q$. This proves the first claim. Let $z$ have type RR. A red edge $zx$ would close the red cycle $z,v,u,x$, and a red edge $zy$ would close $z,u,v,y$. The bounds on blue neighbours apply to $z$ as well.
\end{proof}

\subsubsection{Overlap eleven}
Here $X=Y$ and $|W|=7$. By~\eqref{eq:pattern} the possible balanced $(r,s,p,q)$ are, up to exchange of the roots,
\[
(0,0,3,4),\quad(0,1,2,4),\quad(0,1,3,3),\quad(1,0,3,3),\quad(1,1,2,3).
\]
In all five tuples $p\ge2$ and $q\ge3$ hold. Hence in every case we can choose $x_1,x_2\in P$ and three vertices of $Q$. By Lemma~\ref{lem:pq} each $x_i$ is joined in green to all but at most one of the three, so one of them, $y_0$, is joined in green to both. The $x_i$ do not both miss the same one of the other two vertices, because the nongreen edges form a matching. So these two can be named $y_1,y_2$ in such a way that
\[
y_1\;x_1\;y_0\;x_2\;y_2
\]
is a green path. The search builds the two arms $y_0x_iy_i$, tries all legal colours for $y_0y_i$, and joins the arms by the four remaining edges. No assumption is made about chords. The last two vertices of $W$ are placed by the general search.

Two observations prune this search. The vertices of $P$ share $u$ as a red and $v$ as a blue neighbour, so their red sets on $X$ are disjoint, and so are their blue sets. Two vertices of $P$ with the same star on $X$ would both be green to all of $X$ and could have no green neighbour in $W$. The same holds in $Q$. If $x\in P$ and $y\in Q$ are joined in green, their stars on $X$ also differ. Otherwise, by~\eqref{eq:c4}, each would have at most one red and one blue neighbour in $X$, and they would have at least nine common green neighbours, contrary to Lemma~\ref{lem:r6}.

\subsubsection{Overlap ten}
Here $|W|=6$. By~\eqref{eq:pattern} we have $p,q\le4$. If $p=0$, then $q=4$ and $r=s=1$, so $d_\RR(v)\ge6$, a contradiction. Hence $p,q\ge1$ by symmetry.

Suppose that one of $P,Q$ has at least three vertices. Choose a centre in the other class. By Lemma~\ref{lem:pq} it has two green neighbours in the larger class, which we call leaves. A fourth vertex is chosen as follows.
\begin{enumerate}
\item If the class of the centre has a second vertex, this vertex is joined in green to at least one leaf.
\item Otherwise, if there is a vertex of type RR, it is joined in green to at least one leaf.
\item Otherwise the larger class has at least four vertices, because $1+s$ and its size add up to six and $s\le1$. Then the centre has three green neighbours in it, which we take in list order.
\end{enumerate}
If neither class has three vertices, then $p=q=2$ and $r=s=1$. Take the RR vertex as centre and a green neighbour of it in each of $P$ and $Q$. If these two leaves are joined in blue, the other vertex in the class of the first leaf is joined in green to the second. If they are joined in green, the general search continues from there. In each case these rules only determine which vertices are taken next, and all colours permitted by Lemma~\ref{lem:join} are tried for the unspecified edges. As an additional check, a script confirmed that the required vertices exist in each of the $766$ possible labelled configurations of nongreen edges between the classes for $h=10$ and in each of the $828$ for $h=11$.

\subsection{End of the two-root proof}\label{sec:end}
\begin{computation}\label{comp:glue}
None of the $154$ patterns in Table~\ref{tab:patterns} leads to an admissible colouring of $K_{20}$.
\end{computation}

\begin{proof}[Two-root proof of Theorem~\ref{thm:main}]
An admissible colouring of $K_{20}$ has a pair of roots as in Proposition~\ref{prop:pair}, hence one of the patterns in Table~\ref{tab:patterns}. Its first neighbourhood is a core listed in Computation~\ref{comp:cores}. By Sections~\ref{sec:glue} and~\ref{sec:large} the search reaches the colouring for a suitable order of the remaining vertices, contrary to Computation~\ref{comp:glue}. The colouring of $K_{19}$ in Appendix~\ref{app:lower} shows $R(C_4,C_4,K_4)\ge20$.
\end{proof}

\section{The formal proof in Lean}\label{sec:lean}
Theorem~\ref{thm:main} has been formalized in the proof assistant Lean~4~\citep{lean} in two ways: along the two-root route of Section~\ref{sec:tworoot} and along the one-root route of Section~\ref{sec:oneroot}. Both formal proofs have the same statement, namely that $K_{20}$ has no admissible colouring and that $K_m$ has one for every $m<20$. Neither checks the programs of the preceding sections. Each contains searches of its own, written in Lean and proved to be complete, and each relies on compiled evaluation. We therefore speak of three proofs and a formalization, and not of a fourth proof.

\subsection{The two-root route}\label{sec:leantwo}
The first formal proof consists of four parts.
\begin{enumerate}
\item The lower bound $R(C_4,C_4,K_4)\ge20$ is a theorem in Lean, proved from the matrix for $K_{19}$ in Appendix~\ref{app:lower} by kernel evaluation.
\item Every core of order eleven is, up to relabelling and exchange of red and blue, one of $9\,408$ listed cores, and there is no core of order twelve. The cores are generated there by a separate verified program that does not use nauty. That the listed cores are pairwise inequivalent is not proved in Lean, and it is not needed.
\item Propositions~\ref{prop:four} and~\ref{prop:overlap} are theorems in Lean. Together they say that every admissible colouring of $K_{20}$ has two vertices of green degree eleven with at least seven common green neighbours. The formal proof of Proposition~\ref{prop:four} also contains the bound~\eqref{eq:delta}, and it excludes Case~B of Section~\ref{sec:sat}. It does not check the programs behind Computations~\ref{comp:dense} and~\ref{comp:fixed}. It replaces them by a verified generation of the $C_4$-free graphs with at least $45$ edges, a verified packing search and further refuted formulas. The formal proof of Proposition~\ref{prop:overlap} contains the relabelling of the roots, a verified search showing that the lists of $312$ and $1\,861$ systems are complete, the soundness of the formulas, and their refutations.
\item The gluing step is a search written in Lean, with a formal proof that it misses no colouring. It starts from each of the $9\,408$ cores in both orientations, joins a second root to the first in red with overlap at least seven, and places the remaining vertices one after the other. No case leads to a colouring.
\end{enumerate}
The gluing search in (iv) differs from Computation~\ref{comp:glue}. It does not need balanced roots, so Computation~\ref{comp:low} and Proposition~\ref{prop:pair} are not used and are not formalized. The formal proof therefore confirms the theorem, but not the search counts in Table~\ref{tab:glue} or the programs behind them. The formal proof of $R(4,5)=25$ by \citet{gb} is an earlier example of a formalized gluing argument.

The upper bound rests on the three standard axioms of Lean and on $977$ finite statements evaluated by compiled code (\texttt{native\_decide}), of which $392$ belong to the gluing search. What has to be trusted is therefore not the Lean kernel alone, but also the Lean compiler and the C compiler used for the search. The SAT solver and the scripts that prepare the lists need not be trusted.

On 23 December this formal proof was rebuilt from the unchanged sources on a second machine with a different processor architecture, a laptop with an Apple M2~Pro. The build ran in a Linux virtual machine (arm64) with six cores, whereas the earlier builds had used an x86-64 machine. It took $1$ hour and $46$ minutes and $8.6$ hours of processor time. All steps succeeded, and the list of axioms is identical to that of the first build. This shows that the proof can be reproduced on other hardware. It is not a check by an independent proof checker, since the same version of Lean was used.

\subsection{The one-root route}\label{sec:leanone}
The second formal proof follows Section~\ref{sec:oneroot}. It does not check the programs described there. It contains a search program written in Lean, with a proof that it misses no colouring. This proof includes the choice of $v$. The key by which the Lean program orders the stars is unchanged by the exchange of red and blue (\texttt{key\_flip}), and a colouring with a root is found in one of the two orientations of its core (\texttt{oneRoot\_either}). This program uses parts~(i) and~(ii) of Lemma~\ref{lem:need}, the second with a single vertex $q$, and two further tests that are described with the files. It does not use part~(iii). The search was evaluated in $784$ parts of twelve cores each and found no colouring. This took $39.6$ hours of processor time on four cores. The existence of a root is proved in Lean as in part~(iii) of Section~\ref{sec:leantwo}, from a verified generation of the $C_4$-free graphs with at least $45$ edges. For a red graph with $46$ edges and all green degrees equal to ten it uses $1\,001$ formulas, whose LRAT proofs are checked in Lean.

The resulting theorem has the same statement as the one in Section~\ref{sec:leantwo}. It rests on the three standard axioms and on $819$ statements evaluated by compiled code, of which $784$ are the parts of the search. So the same trust in the Lean compiler and the C compiler is needed as before. Lemma~\ref{lem:demand} and the three parts of Lemma~\ref{lem:need} are also theorems in Lean, and they need the three standard axioms only. All modules other than the parts of the search were built a second time in an empty directory, and four parts of the search were evaluated again there with identical results. The whole search was run once, and everything ran on one machine. The control run for $K_{19}$ and Table~\ref{tab:depth} are not formalized.

\section{Verification}\label{sec:evidence}
\subsection{Two implementations of the two-root proof}
All six computations of Sections~\ref{sec:prelim} and~\ref{sec:tworoot} were programmed again from the text of the draft~\citep{draft}, without access to the original programs. Table~\ref{tab:recomp} compares the results. The second implementation differs in several places. For Computations~\ref{comp:fixed} and~\ref{comp:low} it fixes only the green neighbourhood of the root and calls a SAT solver, for $225$ pairs of graph and root and $127\,987$ neighbourhoods.\footnote{In detail: for the fixed red graph $F$ and every pair $ab$ that is not an edge of $F$, a variable $g_{ab}$ says that $ab$ is green; otherwise it is blue. For the root $u$ and each set $X$ of eleven vertices the solver is called with the following conditions.
\begin{alignat*}{3}
&g_{ab}\vee g_{bc}\vee g_{cd}\vee g_{da}
 &\ \ &\forall\text{ four-cycles }abcd\text{ without edge of }F&\ \ &\text{(no blue $C_4$)}\\
&\neg g_{ab}\vee\neg g_{ac}\vee\neg g_{ad}\vee\neg g_{bc}\vee\neg g_{bd}\vee\neg g_{cd}
 &&\forall\,\{a,b,c,d\}\text{ without edge of }F&&\text{(no green $K_4$)}\\
&\textstyle\sum_{w}g_{vw}\le11
 &&\forall\,v&&\text{(degree bound)}\\
&g_{uz}\ \text{ if }z\in X,\quad\neg g_{uz}\ \text{ otherwise}
 &&\forall\,z\notin N_F(u)\cup\{u\}&&\text{(root)}
\end{alignat*}
Only sets $X$ for which $F[X]$ is the red graph of a core are used.} For Computation~\ref{comp:glue} it uses one search for all overlaps, which branches on the green edges forced by Lemma~\ref{lem:pq}, in place of the special orders of Section~\ref{sec:large}.

The original programs were also run again, on 22 December, on a different machine with a different compiler and version of nauty. This run covered the check of the core catalogue, the dense graphs and their packing, both ways of generating starting positions for Computations~\ref{comp:fixed} and~\ref{comp:low}, all $2\,173$ overlap formulas, and the whole gluing search. Every search counter that does not measure time agreed with the recorded value, and no completion was found. Such a rerun excludes accidental errors of the recorded run, but not errors in the programs. For the latter we rely on the second implementation.

\begin{table}[ht]
\centering\small
\begin{tabular}{lll}
\toprule
Item&Draft~\citep{draft}&Second program\\ \midrule
Triangle-free graphs of order 11 with 19--30 edges&12\,660&12\,660\\
Green types / two-colourings / cores (Table~\ref{tab:cores})&575 / 94\,492 / 9\,408&the same, row by row\\
Cores that extend to order 12&0&0\\
$C_4$-free graphs, order 20, with 44 / 45 / 46 edges&1\,195 / 16 / 1&the same\\
Pairs tested / packings (Computation~\ref{comp:dense})&1\,348 / 0&1\,348 / 0\\
Completions, red graph with $\ge45$ edges&0&0\\
Graph types in Computation~\ref{comp:low} / completions&31 + 21 / 0&31 + 21 / 0\\
Incidence systems, four / five roots&312 / 1\,861&312 / 1\,861\\
Satisfiable overlap formulas&0&0\\
Patterns without balance / balanced / triples&445 / 154 / 32&445 / 154 / 32\\
Completions in the gluing search&0&0\\ \bottomrule
\end{tabular}
\medskip
\caption{Two implementations of the two-root proof.}\label{tab:recomp}
\end{table}

\begin{table}[ht]
\centering
\begin{tabular}{rrrrrrr}
\toprule
&&\multicolumn{2}{c}{original programs}&\multicolumn{2}{c}{second implementation}&\\
\cmidrule(lr){3-4}\cmidrule(lr){5-6}
$h$&patterns&records&seconds&cores with $v$&search nodes&completions\\ \midrule
7&51&10\,628\,597&402.63&7\,033\,291&14\,480\,990\,589&0\\ 8&48&1\,746\,616&61.67&6\,934\,126&1\,140\,201\,772&0\\
9&33&392\,245&63.09&2\,826\,030&146\,010\,869&0\\ 10&17&79\,116&56.38&413\,952&670\,138\,893&0\\
11&5&632\,917&144.92&18\,816&3\,248\,632\,770&0\\ \midrule
Total&154&&728.69&17\,226\,215&19\,685\,974\,893&0\\ \bottomrule
\end{tabular}
\medskip
\caption{The gluing search in both implementations. All $9\,408$ cores were used in both orientations. For $h\le10$ a record is a completed union of the two neighbourhoods, for $h=11$ a completed placement of the green path. Records are counted with repetitions. The counters of the two implementations measure different things and are not comparable.}\label{tab:glue}
\end{table}

A search that finds nothing must be shown to be able to find something. The original programs reconstruct admissible colourings of $K_{19}$ from the seven nongreen root pairs of the matrix for $K_{19}$ in Appendix~\ref{app:lower}~\citep{draft}. The second gluing program does so from all $14$ ordered pairs. On $21$ truncated problems with $59\,338$ labelled completions in total, its output agrees exactly with an enumeration by a SAT solver.

\subsection{Comparison of the catalogues}
The SAT proof and the two-root proof use catalogues of the same objects made by different programs. We compared them by canonical labelling with nauty. The $18\,812$ cores in Section~\ref{sec:sat} are closed under exchange of red and blue, four of them are isomorphic to their own exchange, and up to exchange they are exactly the $9\,408$ cores of Computation~\ref{comp:cores}, as $2\cdot9\,408-4=18\,812$ requires. The $1\,212$ graphs of Computation~\ref{comp:dense} also agree as sets. In addition, each catalogue of Section~\ref{sec:sat} had been built twice. The second construction of the cores adds one vertex at a time and uses no SAT solver.

The record of the certified run lists every one of the $94\,079$ cases exactly once, each as refuted with an accepted proof. The $48$ colourings of $K_{19}$ were tested again by separate code. They are admissible and pairwise inequivalent, and none has a legal star for a twentieth vertex. The cases in which they must occur, computed from their roots, are exactly the $53$ cases with solutions.

The number $575$ of green types also agrees with the size of the corresponding set in~\citet[Table~5.2]{narvaez}. The other two sets in that table, with $587$ and $243\,997$ graphs, were recounted in both implementations with the same result.

\subsection{Certificates}\label{sec:cert}
Certificates checked outside the solver exist for Computation~\ref{comp:sat} and for Computation~\ref{comp:overlap}. In the second case the formulas were built inside the proof assistant Lean~4, and its verified LRAT checker accepted a proof for each of the $312$ and $1\,861$ formulas. The formal proofs are the subject of Section~\ref{sec:lean}.

\subsection{What remains open to doubt}
The formal proofs of Section~\ref{sec:lean} leave the least to be trusted: the definitions in the statement, which are short, the Lean system, and the compilers named there. They have not been checked by the kernel alone, and they have not been examined by anyone outside this project.

In the SAT proof the refutations are certified. What has to be trusted there is the reduction in Section~\ref{sec:sat}, the encoding, and the completeness of the two catalogues. The generators of the dense graphs in the SAT proof and in the two-root proof use the same recursion~\eqref{eq:thr}, although the programs are different. The reductions and the encoding are short enough to be checked by hand, and we regard this as the most useful task for an independent reader.

The one-root proof was added last and has been checked least. The search of Section~\ref{sec:oneroot} exists in two implementations in C++ without certificates, both written by the same AI system, and in the Lean version, whose search was evaluated once.

In the two-root proof as written here the steps are supported to different degrees. Computation~\ref{comp:overlap} has certificates (Section~\ref{sec:cert}). Computations~\ref{comp:low} and~\ref{comp:glue} rest on programs and solver answers without certificates, in two implementations each. For Computations~\ref{comp:cores}, \ref{comp:dense} and~\ref{comp:fixed}, or for the statements derived from them, there are the formal proofs of Section~\ref{sec:leantwo}.

\subsection{Computing effort}\label{sec:effort}
Table~\ref{tab:effort} lists the recorded running times. The machines differ, so the times show orders of magnitude and are not a comparison of the programs.
\begin{table}[ht]
\centering\small
\begin{tabular}{lrrr}
\toprule
computation&processor time&elapsed time&cores\\ \midrule
\emph{SAT proof (Claude)}\\
\quad $94\,079$ formulas, without certificates&$76.3$ h&not recorded&12\\
\quad $94\,079$ formulas, with certificates&$120.5$ h&$10.2$ h&12\\
\quad calibration on $K_{21}$&$17.3$ h&$1.4$ h&12\\
\quad colourings of $K_{19}$ (Theorem~\ref{thm:k19})&$137$ h&$11.5$ h&12\\ \midrule
\emph{One-root proof (Claude)}\\
\quad search of Computation~\ref{comp:one}&$11.3$ h&not recorded&--\\
\quad the same search, second program&$59.5$ h&$10.0$ h&6\\ \midrule
\emph{Two-root proof, original programs (ChatGPT)}\\
\quad gluing search, recorded run&$0.2$ h&not recorded&1\\
\quad gluing search, rerun by Claude&$0.8$ h&not recorded&4\\ \midrule
\emph{Two-root proof, second implementation (Claude)}\\
\quad all six computations&about $6$ h&$1.8$ h&6\\ \midrule
\emph{Formal proofs (Claude)}\\
\quad two-root route, gluing search&$11.7$ h&$3.0$ h&4\\
\quad two-root route, all other parts&not recorded&about $1$ h&4\\
\quad two-root route, complete rebuild on a laptop&$8.6$ h&$1.8$ h&6\\
\quad one-root route, search&$39.6$ h&about $10$ h&4\\ \bottomrule
\end{tabular}
\medskip
\caption{Computing times.}\label{tab:effort}
\end{table}

For the SAT proof, $36$ hours passed between the first run of a SAT solver on this problem, on the morning of 15 December, and the end of the certified run on the evening of 16 December. This includes idle time. The table omits test runs that hit their time limits and an enumeration that was stopped after $9.5$ hours.

The second implementation took less than two hours from the request to the last result. This includes reading the draft and writing the programs. Its processor time is an estimate. The gluing search accounts for about $5.2$ hours, extrapolated from the elapsed times of $20$ of its $24$ single-threaded parts, and the SAT runs for about one hour.

For the original programs only the gluing search has a recorded total, $12$ minutes and $9$ seconds on one processor. According to ChatGPT's own summary, its project files span about $6$ hours and $21$ minutes up to the first computational result and about $25$ hours up to the finished draft and its checks, including breaks. The total processor time was not recorded.

\section{Consequences for other Ramsey numbers}\label{sec:consequences}
The results of this section follow from Theorem~\ref{thm:main} by short arguments. They are not part of the formalization in Lean. The new value lowers the known upper bounds for some larger parameters. By itself it gives no new lower bounds, since $R(C_4,C_4,K_4)\ge20$ was known. We use the counting argument behind~\citet[Theorem~6]{br}, with integral degrees. In a graph without a four-cycle any two vertices have at most one common neighbour, so its degrees satisfy
\begin{equation}\label{eq:cherries}
\sum_v\binom{d(v)}2\le\binom n2 .
\end{equation}
For a given number of edges the left side is least when the degrees differ by at most one. With $322$ edges on $72$ vertices it is at least $68\binom92+4\binom82=2560>2556=\binom{72}2$, and with $1148$ edges on $170$ vertices it is at least $86\binom{14}2+84\binom{13}2=14378>14365=\binom{170}2$. Hence
\begin{equation}\label{eq:exbounds}
\ex(72,C_4)\le321,\qquad \ex(170,C_4)\le1147 .
\end{equation}

\begin{corollary}\label{cor:four}
$R(C_4,C_4,K_3,K_4)\le72$ and $R(C_4,C_4,K_4,K_4)\le170$.
\end{corollary}
\begin{proof}
We use $R(C_4,C_4,K_3,K_3)\le35$ from Boza's \citeyearpar{boza} preprint. In a colouring of $K_{72}$ that avoids $(C_4,C_4,K_3,K_4)$, the neighbourhood of a vertex in the third colour avoids $(C_4,C_4,K_4)$ and has at most $19$ vertices by Theorem~\ref{thm:main}. The neighbourhood in the fourth colour avoids $(C_4,C_4,K_3,K_3)$ and has at most $34$ vertices. So every vertex has at least $71-19-34=18$ edges in the first two colours, which together have at least $72\cdot18/2=648$ edges. This exceeds $2\cdot321\ge2\ex(72,C_4)$, see~\eqref{eq:exbounds}.

In a colouring of $K_{170}$ that avoids $(C_4,C_4,K_4,K_4)$, the first bound limits the degrees in the last two colours to $71$. The first two colours then have degree sum at least $169-142=27$ at every vertex and at least $170\cdot27/2=2295$ edges. This exceeds $2\cdot1147\ge2\ex(170,C_4)$.
\end{proof}

The previous bounds were $73$ and $173$~\citep{boza}, and $75$ and $177$~\citep{br} before that. The formula of~\citet[Theorem~6]{br} alone gives $72$ and $171$ from the same input. With the published bound $R(C_4,C_4,K_3,K_3)\le36$~\citep{xr} in place of $35$, the same argument gives $73$ and $173$. The survey \citep[\S 6.3.3(a)]{ds1} records the lower bounds $49$~\citep{wesley} and $87$~\citep{xsr}. For the second number two preprints report more, $88$~\citep{boza} and $97$~\citep{shankar}. We tested the colouring of $K_{96}$ given for the last bound with a program of our own: it has no $C_4$ in its first two colours and no $K_4$ in the other two.

\begin{corollary}\label{cor:five}
$27\le R(C_4,C_4,K_5)\le32$.
\end{corollary}
\begin{proof}
In a colouring of $K_{32}$ that avoids $(C_4,C_4,K_5)$ every green degree is at most $19$, since the green neighbourhood of a vertex avoids $(C_4,C_4,K_4)$ and Theorem~\ref{thm:main} applies. So red and blue have at least $32\cdot12/2=192$ edges. But $\ex(32,C_4)=92$~\citep{am}. For the lower bound, the matrix for $K_{26}$ in Appendix~\ref{app:lower} is a colouring without red or blue $C_4$ and without green $K_5$.
\end{proof}

\begin{corollary}\label{cor:kn}
For every $n\ge4$,
\[
R(C_4,C_4,K_n)<n^2+3n\ln n .
\]
Moreover $R(C_4,C_4,K_n)\le47,\,64,\,84,\,106,\,130$ for $n=6,\dots,10$.
\end{corollary}
\begin{proof}
Put $r_4=20$ and $r_n=r_{n-1}+3+\bigl\lceil\sqrt{4r_{n-1}+5}\,\bigr\rceil$ for $n\ge5$. In a colouring that avoids $(C_4,C_4,K_n)$ the green neighbourhood of a vertex avoids $(C_4,C_4,K_{n-1})$. So~\citet[Theorem~6]{br}, with two colours for $C_4$ and one further colour, gives $R(C_4,C_4,K_n)\le r_n$ by induction, starting from Theorem~\ref{thm:main}. Let $z_n=\sqrt{4r_n+5}$. Since $r_{n-1}+3+z_{n-1}\le r_n<r_{n-1}+4+z_{n-1}$, we have
\[
(z_{n-1}+2)^2<z_n^2<(z_{n-1}+2)^2+12 .
\]
The left inequality gives $z_{n-1}+2\ge z_4+2(n-4)>2n$, because $z_4=\sqrt{85}>8$. The right one then gives $z_n<z_{n-1}+2+6/(z_{n-1}+2)<z_{n-1}+2+3/n$. Summing up, and using $\sum_{k=5}^n1/k<\ln n-\ln4$, we get
\[
z_n<\sqrt{85}-8-3\ln4+2n+3\ln n<2n+3\ln n-2.9
\]
for $n\ge5$, and this also holds for $n=4$. Squaring gives
\[
4r_n+5<(2n+3\ln n-2.9)^2=4n^2+12n\ln n+9\ln^2n-11.6\,n-17.4\ln n+8.41 .
\]
Since $9\ln^2n<5n$ and $n\ge4$, the right side is less than $4n^2+12n\ln n$. Hence $r_n<n^2+3n\ln n$.

For small $n$ the count with integral degrees does better. Let $R(C_4,C_4,K_{n-1})\le r$ and consider a colouring of $K_N$ that avoids $(C_4,C_4,K_n)$. Every green degree is at most $r-1$, so red and blue together have at least $N(N-r)/2$ edges, and one of them has at least half of these. Table~\ref{tab:kn} lists values of $N$ for which this contradicts~\eqref{eq:cherries}. The first step, from $r=20$ to $N=32$, is Corollary~\ref{cor:five}.
\end{proof}

\begin{table}[ht]
\centering
\begin{tabular}{rrrrrr}
\toprule
$n$&$r$&$N$&edges in one colour&least value of $\sum_v\binom{d(v)}2$&$\binom N2$\\ \midrule
6&32&47&177&1\,162&1\,081\\
7&47&64&272&2\,048&2\,016\\
8&64&84&420&3\,780&3\,486\\
9&84&106&583&5\,830&5\,565\\
10&106&130&780&8\,580&8\,385\\ \bottomrule
\end{tabular}
\medskip
\caption{The steps in the proof of Corollary~\ref{cor:kn}. A graph without a four-cycle on $N$ vertices cannot have the number of edges in the fourth column.}\label{tab:kn}
\end{table}

For large $n$ the bound of Corollary~\ref{cor:kn} is weaker than $R(C_4,C_4,K_n)\le R(C_4,C_4,C_4,K_n)=O(n^2/\log^2n)$, a result of Alon and R\"odl recorded in~\citet[\S6.3.3(j)]{ds1}. Its merit is that it has no unspecified constant. Its form does not depend on Theorem~\ref{thm:main}. Starting from the earlier bound $21$, the same proof gives the same inequality, and each of the values for $n=5,\dots,10$ is larger by one.

Let $K_5-P_3$ be $K_5$ without two adjacent edges, that is, $K_4$ with a fifth vertex joined to two of its vertices.

\begin{corollary}\label{cor:k5p3}
$R(C_4,C_4,K_5-P_3)=20$. Hence $R(C_4,C_4,G)=20$ for every graph $G$ with $K_4\subseteq G\subseteq K_5-P_3$, in particular for $K_4$ with a pendant edge.
\end{corollary}
\begin{proof}
The lower bound holds since $K_4\subset K_5-P_3$. By Theorem~\ref{thm:main} a colouring of $K_{20}$ without red or blue $C_4$ has a green $K_4$, on a set $A$ say. If there is no green $K_5-P_3$, then each of the other $16$ vertices has at most one green edge to $A$. So it has at least three red or blue edges to $A$, and two of these have the same colour. There are $6\cdot2=12$ choices of a pair in $A$ and a colour, so two vertices share one, which gives a four-cycle in that colour.
\end{proof}

We do not know whether Corollaries~\ref{cor:five}, \ref{cor:kn} and~\ref{cor:k5p3} have been stated before.

\clearpage
\appendix
\section{Colourings for the lower bounds}\label{app:lower}
The following matrix is the colouring of $K_{19}$ of \citet[Fig.~4]{dd}. The entries $1,2,3$ stand for red, blue and green.
\begin{center}\small\ttfamily
01233 23313 23313 3233\\*
10332 23323 13133 1332\\*
23023 31333 23312 1113\\*
33202 32133 31313 2331\\*
32320 12313 31333 1332\\[0.7ex]
22331 03213 12333 2133\\*
33122 30333 32323 1231\\*
33313 23031 31232 2313\\*
12331 13303 23223 3331\\*
33333 33130 32231 3122\\[0.7ex]
21233 13323 03323 3133\\*
33311 22132 30323 1333\\*
31333 33222 33031 3311\\*
13113 32323 22303 3133\\*
33233 33231 33130 3121\\[0.7ex]
31121 21233 31333 0333\\*
23133 12331 13311 3023\\*
33133 33132 33132 3202\\*
32312 31312 33131 3320
\end{center}
It has $38$ red, $37$ blue and $96$ green edges. The red and blue graphs satisfy~\eqref{eq:c4}, and each of the $3\,876$ four-element sets contains a nongreen edge. Both facts are easily checked by a short program. The green degrees are $9$, $10$ and $11$, occurring $4$, $9$ and $6$ times.

The next two matrices, in the same notation, are colourings without red or blue $C_4$ and without green $K_5$. The left one is a colouring of $K_{26}$. It was found by a tabu search and is used in Corollary~\ref{cor:five}. The right one is an earlier colouring of $K_{25}$, found by simulated annealing. It is kept here for the record and is no longer needed for Corollary~\ref{cor:five}.
\begin{center}\small
\begin{tabular}{@{}c@{\qquad\qquad}c@{}}
{\ttfamily\begin{tabular}[t]{@{}l@{}}
03323 33321 33333 33331 33312 1\\
30321 13133 21332 13313 32333 3\\
33033 13333 33223 21333 23333 1\\
22303 33311 33321 13333 33321 3\\
31330 32131 12323 33233 12333 3\\[0.7ex]
31133 03333 23233 12333 33133 2\\
33332 30223 13323 33133 33133 1\\
31331 32023 23313 33133 33233 3\\
23313 32201 33332 33113 33332 2\\
13311 33310 33333 33332 33322 1\\[0.7ex]
32331 21233 03133 33233 33213 3\\
31332 33333 30331 33312 22333 1\\
33233 23333 13013 11333 23333 2\\
33222 32133 33103 21133 33321 3\\
32313 33323 31330 33323 12133 2\\[0.7ex]
31213 13333 33123 02333 33332 3\\
33133 23333 33113 20323 11332 1\\
33332 31113 23313 33033 33132 3\\
31333 33313 31332 32301 21233 3\\
13333 33332 32333 33310 21112 3\\[0.7ex]
33231 33333 32231 31322 01233 3\\
32332 33333 32332 31311 10333 3\\
33333 11233 23331 33121 23023 3\\
13323 33332 13323 33331 33201 2\\
23313 33322 33313 22232 33310 3\\[0.7ex]
13133 21321 31232 31333 33323 0
\end{tabular}}&
{\ttfamily\begin{tabular}[t]{@{}l@{}}
01313 21233 13233 23333 23133\\
10313 33322 33331 13323 23333\\
33033 32311 33232 33332 31133\\
11303 33121 33333 23233 13333\\
33330 23333 32333 31333 12131\\[0.7ex]
23332 03231 12333 33122 33331\\
13233 30333 33132 23321 32133\\
23313 23033 23313 31133 33323\\
32123 33302 33331 33332 11233\\
32113 13320 22332 33331 33333\\[0.7ex]
13333 13232 03322 33113 33312\\
33332 23332 30331 32331 33331\\
23233 31333 33033 12311 31233\\
33333 33133 23301 31223 33313\\
31233 32312 21310 33331 33313\\[0.7ex]
21323 32333 33133 03313 23333\\
33331 33133 32213 30233 31221\\
33323 13133 13323 32023 33323\\
32333 22333 13123 13203 13313\\
33233 21321 31131 33330 33333\\[0.7ex]
22311 33313 33333 23313 03332\\
33132 32313 33133 31333 30232\\
13131 31323 33233 32333 32032\\
33333 33233 13311 32213 33303\\
33331 13333 21333 31333 22230
\end{tabular}}\\[1.5ex]
$K_{26}$&$K_{25}$
\end{tabular}
\end{center}
The colouring of $K_{26}$ has $58$ red, $58$ blue and $209$ green edges. Any two vertices have at most one common red and at most one common blue neighbour, and the largest green clique has four vertices. The search minimises the number of red and blue four-cycles and green $K_5$, recolours one edge per move and forbids the reversal of a move for $8$ to $19$ moves. This colouring cannot be extended by a vertex, according to a SAT solver. We do not know whether $K_{27}$ has such a colouring. The colouring of $K_{25}$ has $53$ red, $53$ blue and $194$ green edges.

\section{An induced pentagon in every core}\label{app:pentagon}
The following result explains why Table~\ref{tab:cores} ends at $26$ edges, by the count given in Section~\ref{sec:cores}. It is not used in the proof of Theorem~\ref{thm:main}.

\begin{proposition}\label{prop:pentagon}
In every core of order eleven the green graph contains an induced five-cycle.
\end{proposition}
\begin{proof}
Let $H$ be the green graph. Since $\ex(11,C_4)=18$, we have $e(H)\ge55-2\cdot18=19$. By Lemma~\ref{lem:r6} the independence number of $H$ is at most five, so $H$ is not bipartite. Suppose that $H$ has no five-cycle. As $H$ is triangle-free, a shortest odd cycle $C$ has length $\ell\ge7$, and it has no chord.

\emph{Step 1: the structure of $H$.} A vertex outside $C$ has at most two neighbours on $C$. Three or more would divide $C$ into arcs of length at least two, one of which is odd and has length at most $\ell-4$, and this arc would close a shorter odd cycle. By Mantel's theorem
\[
19\le e(H)\le\ell+2(11-\ell)+\floor{(11-\ell)^2/4}.
\]
The right-hand side is $19$, $14$ and $11$ for $\ell=7,9,11$. So $\ell=7$ and equality holds. The four outside vertices induce a four-cycle, and each has exactly two neighbours on $C$.

Number $C$ modulo seven. The two neighbours of an outside vertex are at distance two on $C$, since distance one gives a triangle and distance three a five-cycle. Call an outside vertex with neighbours $i-1$ and $i+1$ a copy of $i$. Adjacent outside vertices are copies of consecutive numbers. If their numbers were equal or at distance two, they would have a common neighbour and form a triangle. If they were copies of $0$ and $3$, their neighbours $6$ and $4$ would close a five-cycle through $5$. In the four-cycle of outside vertices, one opposite pair must copy the same number, since two different vertices of $C$ do not have two common neighbours on $C$. We may take this number to be $0$. The other two outside vertices are copies of $1$ or $6$. Hence $V(H)$ is a cyclic sequence of independent sets
\[
A,\;L,\;\{q\},\;\{s\},\;\{p\},\;\{r\},\;D,
\]
where consecutive sets, including the last and the first, are completely joined and there are no other edges. Here $|A|=3$, and $(|L|,|D|)$ is $(2,2)$ or, up to reflection, $(3,1)$.

\emph{Step 2: the singletons.} The nongreen edges among $p,q,r,s$ form the path $p\,q\,r\,s$, and all edges from these vertices to $A$ are nongreen. If $A$ spanned a red triangle, then each of the four would have at most one red neighbour in $A$, hence two blue ones, and two of them would share a blue pair. The same holds with the colours exchanged. So we may write $A=\{x,y,z\}$ with $xy,yz$ red and $xz$ blue. Label each of the four by its set of red neighbours in $A$. No label contains both $x$ and $z$, which already share the red neighbour $y$. No label occurs twice, since a repeated label would repeat a pair in one colour. An empty label would use all three blue pairs, so the other three labels would have two elements each, but only $\{x,y\}$ and $\{y,z\}$ are available. The four labels are therefore among $xy,x,y,z,yz$. A colour is forbidden for an edge between two singletons exactly if there is a path of length three in this colour through $A$ between them. This leaves
\[
xy\text{--}x\text{ blue},\qquad x\text{--}z\text{ red},\qquad z\text{--}yz\text{ blue},
\]
and no colour for any other pair of labels. Hence, after exchanging $x$ and $z$ if necessary, $p,q,r,s$ have the labels $xy,x,z,yz$, and $pq$, $qr$, $rs$ are blue, red, blue.

\emph{Step 3: the sets $L$ and $D$.} All edges from $L$ to $p,r,s$ and from $D$ to $s,q,p$ are nongreen, as are all edges within $L\cup D$. Record a vertex of $L$ by its colours to $(p,r,s)$ and a vertex of $D$ by its colours to $(s,q,p)$. The vertices $r,s$ share the red neighbour $z$ and the blue neighbour $x$, so the last two letters of a word for $L$ differ. The vertices $p,s$ share the red neighbour $y$, so the first and last letters are not both red. By reflection the same rules hold for $D$. The possible words are
\[
U=(R,R,B),\qquad V=(B,R,B),\qquad W=(B,B,R),
\]
and no word occurs twice in $L$ or twice in $D$, since it would repeat a pair in one colour. We write $U',V',W'$ for the words in $D$.

In $L$, the vertex $W$ is joined in red to $U$ and to $V$, if they are present, since a blue edge would close a blue four-cycle through $r$ and $s$. If $|L|=3$, then $U$ and $V$ have the common red neighbours $W$ and $r$, a contradiction. The same holds for $D$, so $|L|=|D|=2$.

Suppose that $L$ contains $U$ and $V$. The set $D$ contains $U'$ or $V'$. If it contains $V'$, then $V$ and $V'$ share the blue neighbours $p,s$. If it contains $U'$, then $U'$ is joined in blue to $U$ and $V$, because of the red paths through $r$ and $q$, and $U,V$ share the blue neighbours $s,U'$. Both are impossible. So $L$, and by reflection $D$, contains $W$ or $W'$, respectively. The edge $WW'$ is red, because $W,p,q,W'$ is a blue path. If $U\in L$, then $U,W,W',p$ is a red four-cycle, and by reflection $U'\notin D$. So $V\in L$ and $V'\in D$, but these share the blue neighbours $p$ and $s$. This contradiction proves that $H$ has a five-cycle, and it is induced because $H$ is triangle-free.
\end{proof}

\section{Software and data}\label{app:data}
\emph{Archive for this paper.} The programs, data and logs for the three proofs and for both formal proofs are deposited at Zenodo under the DOI
\begin{center}\url{https://doi.org/10.5281/zenodo.25728749}\end{center}
as the file \texttt{ramsey-c4-c4-k4-2.0.tar.gz} (version~2.0, 19~MB) with the SHA-256 digest
\begin{center}\footnotesize\texttt{5a79aea48f1ab4d47191da4be05946b829bb7002c62db272ee6fd2212edda6d5}\end{center}
Its file \texttt{README.txt} says where the computations of this paper are found. The items below describe its parts.

\emph{SAT proof.} The encoder, both catalogues, the list of digests and solving times for the $94\,079$ formulas, and the $48$ colourings of $K_{19}$. The versions are CaDiCaL~3.1.0 (commit \texttt{952ed0d}), \texttt{lrat-check} from the repository \texttt{drat-trim} (commit \texttt{2e3b2dc}) and nauty~2.9.3. The file of digests has the SHA-256 digest
\begin{center}\footnotesize\texttt{b4d4aabb78e902fd128ec6dec2546e5c586d9ca1ddfb9373549f99147f813033}\end{center}

\emph{One-root proof.} The search program, its $1\,176$ logs, the control run for $K_{19}$, and the Lean files with the list of axioms.

\emph{Two-root proof, original programs.} They use Python~3.11, CaDiCaL~1.9.5 through PySAT~\citep{pysat}, C++20 and nauty~2.9.3. The archive \texttt{Ramsey-gluing.zip} has the SHA-256 digest
\begin{center}\footnotesize\texttt{aee1bdd7cd9f008a988c511f0c157dc644d6cec563132c7942b3c7c187754597}\end{center}
It was not available when the second implementation was written.

\emph{Two-root proof, second implementation.} The programs and logs use nauty~2.8.8, CaDiCaL~1.9.5 and Glucose~4 through PySAT. Glucose confirmed all five-root formulas and $50$ of the $312$ four-root formulas before it was stopped.

\emph{Formalization, two-root route.} The files for Lean~4.37.1, without Mathlib. The LRAT proofs are not included because of their size, about $24$ gigabytes as text. The build regenerates them with CaDiCaL~2.1.3 and checks them. On a machine with four cores this took about an hour, and the gluing search took another three hours ($11.7$ hours of processor time). All parts were then built a second time from the packaged sources, starting from an empty directory. This was done on the same machine with the same Lean installation, with interruptions, and it gave the same list of axioms. For the rebuild on a second machine see Section~\ref{sec:leantwo}.

The items other than the original programs are also provided as ancillary files. The programs are available under the MIT License, the data, logs and accompanying notes under CC~BY~4.0.

\section*{AI usage}
\noindent This section records who contributed what, and summarizes the prompts. All dates are from December 2026.

\smallskip\noindent\textbf{The SAT proof (Claude, 12--18 December).}
The author asked Claude to try a SAT solver on $R(C_4,C_4,K_4)$. All cases for $K_{20}$ were refuted by 16 December. At the author's request Claude then searched the literature, repeated the run with proof certificates, built both catalogues a second time and wrote up the proof (Section~\ref{sec:sat}). Further prompts asked for a proof with less enumeration, which was not found, for a closer reading of~\citet{narvaez}, which led to Remark~\ref{rem:narvaez}, and for the classification in Theorem~\ref{thm:k19}.

\smallskip\noindent\textbf{The two-root proof (ChatGPT, 18--19 December).}
After this computation the author worked with ChatGPT, in a Codex session, without telling it the earlier result. ChatGPT produced the programs and a 19-page draft of a different proof~\citep{draft}. Sections~\ref{sec:prelim} and~\ref{sec:tworoot} and Appendix~\ref{app:pentagon} follow that draft, apart from the notes on the origin of the results in Section~\ref{sec:prelim}. Its contributions are the bound of at least four vertices of green degree eleven, the overlap argument, the reduction to $154$ balanced incidence patterns, the vertex-by-vertex gluing, and the structural result in Appendix~\ref{app:pentagon}. 

The session used \texttt{gpt-6.2-sol} for the literature review and a first exploration, and \texttt{gpt-6.3-astra} for all later work, both with the reasoning setting \texttt{xhigh}. The author asked it to review the literature, to investigate four approaches in depth, and to compare their computational cost and their value for a readable proof. A further prompt had the gluing search carried out. The author then asked for a paper, and for a check whether the result depends critically on Chapter~5 of~\citet{narvaez}.

\smallskip\noindent\textbf{Checking and writing (Claude, 20--22 December).}
The author asked Claude to read the draft critically and, if it found no error, to redo all computations. Claude found two slips of notation, corrected here, and wrote new programs for all six computations without access to the draft's code. When the original programs became available, Claude also ran them again. The author then asked for a formalization in Lean, which now covers the whole theorem (Section~\ref{sec:leantwo}). Claude then wrote the present text from the draft and from the records of the earlier sessions, at the author's request. The consequences in Section~\ref{sec:consequences} were also worked out by Claude.

\smallskip\noindent\textbf{The one-root proof (Claude, 23--24 December).}
The author asked Claude to search carefully for structural statements that explain the result or simplify its computation. This led to the proof with one root in Section~\ref{sec:oneroot}, and at the author's request Claude formalized it in Lean. The author asked for it to be included, and on 28 December decided the order in which the three proofs are presented.

\smallskip\noindent\textbf{What this means for the reader.}
ChatGPT was not told the result of the SAT proof, but the author knew it when directing the two-root proof. The programs are separate to the following extent. The programs of the SAT proof and the original programs of the two-root proof were written without knowledge of each other, and each set builds its own catalogues. The second implementation of the two-root proof was written from the text of the draft, without the original programs, and it also builds its own catalogues. The two programs of the one-root search were both written by Claude, the second from the text of Section~\ref{sec:oneroot}, and both read the list of cores made by that second implementation. The two formal proofs contain searches of their own and generate their lists in Lean; the one-root route reuses the basic modules of the two-root route. In their ideas the computations are not separate: the author knew the result of the SAT proof when directing the two-root proof, and each later piece of work was done with knowledge of the earlier ones. Section~\ref{sec:evidence} states what has been checked, how, and what has not.

\end{document}